\documentclass[11pt,a4paper]{article}
\usepackage[T1]{fontenc}
\usepackage{lmodern}
\usepackage[margin=27mm,headheight=15pt]{geometry}
\usepackage{amsmath,amssymb,amsthm,mathtools}
\usepackage{xcolor,enumitem,booktabs,array,microtype,fancyhdr}
\usepackage{hyperref}

\hypersetup{hidelinks,
 pdftitle={Strict Mass Monotonicity for the Two-Dimensional Gross-Pitaevskii Equation with Harmonic and Quartic Traps},
 pdfauthor={Mengxue Bai}}
\newtheorem{theorem}{Theorem}[section]
\newtheorem{lemma}[theorem]{Lemma}
\newtheorem{proposition}[theorem]{Proposition}
\newtheorem{corollary}[theorem]{Corollary}
\theoremstyle{remark}
\newtheorem{remark}[theorem]{Remark}

\numberwithin{equation}{section}
\newcommand{\R}{\mathbb R}
\newcommand{\dd}{\,dx}

\newcommand{\eps}{\varepsilon}
\newcommand{\chem}{\mathrm{chem}}
\allowdisplaybreaks
\setlist{itemsep=3pt,topsep=5pt}
\title{Strict Mass Monotonicity for the Two-Dimensional Gross--Pitaevskii Equation with Harmonic and Quartic Traps}
\author{Mengxue Bai\thanks{Corresponding author: mengxuebai@163.com.}\\[3pt]
\small School of Mathematics, Southwest Minzu University,
\small  Chengdu 610041, China}
\date{}
\begin{document}
\maketitle
\begin{abstract}
This paper is concerned with the two-dimensional focusing cubic
Gross--Pitaevskii equation with the harmonic trap $V(r)=r^2$ and the
quartic trap family $V_\varepsilon(r)=r^2+\varepsilon r^4$, where
$\varepsilon>0$ is fixed. The mass of the positive standing wave has a strictly positive frequency derivative on \((-2,\infty)\) for the
harmonic trap and on \((-\lambda_0(\varepsilon),\infty)\) for every member
of the quartic trap family, where \(\lambda_0(\varepsilon)\) is the lowest
eigenvalue of \(-\Delta+V_\varepsilon\). The mass map is proved to be a $C^1$
diffeomorphism onto $(0,m_q)$, where $m_q$ is the free critical mass.
Uniqueness and constrained minimality of positive normalized solutions are
proved for every subcritical mass. The strict concavity of the constrained
energy is also established. For both traps in two dimensions, the squared radial
profile is strictly convex as a function of $2V(r)+rV'(r)$. Subtracting a
secant line in this variable rules out zero slope without a sign assumption
on the frequency derivative at the origin. Variational comparisons determine
the sign and the endpoint limits. Orbital stability of the normalized
ground states is proved in the harmonic case.
\end{abstract}


\medskip

\section{Introduction and main results}
\subsection{The Gross--Pitaevskii equation and the harmonic model}
\label{subsec:harmonic-model}

This paper is concerned with the two-dimensional focusing Gross--Pitaevskii
equation
\begin{equation}
i\partial_t\varphi+\Delta\varphi-|x|^2\varphi+|\varphi|^2\varphi=0,
\qquad t\ge 0,\ x\in\R^2 .
\label{eq:gp}
\end{equation}
This cubic nonlinear Schr\"odinger equation models a Bose--Einstein
condensate with attractive interactions in a harmonic
trap~\cite{dalfovo,zhang00}. In two dimensions the cubic nonlinearity is
mass-critical. We are interested in the stability of standing waves of
\eqref{eq:gp}. For general background on nonlinear dispersive equations,
see \cite{taobook}.
\par Removing the harmonic potential, we obtain the free equation
\[
i\partial_t\varphi+\Delta\varphi+|\varphi|^2\varphi=0,
\qquad t\ge 0,\ x\in\R^2 ,
\]
for which Weinstein~\cite{weinstein83} identified the critical mass $m_q$
by means of the sharp Gagliardo--Nirenberg inequality. In terms of the
unique positive radial ground state $q$~\cite{kwong}, we have
\begin{equation}
-\Delta q+q-q^3=0,
\qquad
m_q=\int q^2\dd .
\label{eq:q}
\end{equation}
The free equation is globally well-posed below $m_q$~\cite{ktv09,weinstein83}
and admits blow-up solutions at and above $m_q$~\cite{weinstein83}.
All its solitons are unstable~\cite{berestyckicazenave,weinstein83}.
The ground states have mass $m_q$, and there are no solitons of smaller
mass~\cite{carles,weinstein83}.
\par We now consider standing waves $\varphi=e^{i\omega t}Q(x)$ of
\eqref{eq:gp}, where $Q$ satisfies
\begin{equation}
-\Delta Q+|x|^2Q+\omega Q-Q^3=0,
\qquad Q\in H,\ Q>0 .
\label{eq:stationary}
\end{equation}
By Proposition~\ref{prop:fixed-frequency}, positivity forces $\omega>-2$.
\par In two dimensions the cubic scaling
$\varphi(t,x)\mapsto\lambda\varphi(\lambda^2t,\lambda x)$ preserves mass.
It leaves the free equation invariant but changes the coefficient of
$|x|^2$ in \eqref{eq:gp} to $\lambda^4$. Thus it cannot generate the
frequency branch at a fixed trap strength.
\par The two standard approaches to orbital stability are the variational
method of Cazenave and Lions~\cite{cazenavelions} and the spectral method
of Weinstein~\cite{weinstein85,weinstein86}, further developed by
Grillakis, Shatah and Strauss~\cite{gss1,gss2}. See also \cite{lecoz}.
\par For \eqref{eq:gp}, Zhang~\cite{zhang00} established the existence of
energy minimizers and the orbital stability of the minimizing set below
$m_q$. Orbital stability of ground-state standing waves was proved by
Fukuizumi and Ohta~\cite{fukuizumiohta} for $\omega>-2$ sufficiently close
to $-2$ and by Fukuizumi~\cite{fukuizumi} for sufficiently large $\omega$.
These results alone do not give orbital stability of each positive
standing wave at intermediate frequencies.
\par In one dimension, Fukaya, Ikeda and Kikuchi~\cite{fik} proved orbital
stability of ground-state standing waves for $1<p\le5$ and every
$\omega>-\inf\sigma(-\Delta+V)$ under Assumption~1.1 and (V1)--(V2).
The latter conditions require, in particular, that $V$ be even and
nonconstant, with $V$ and $2V+rV'$ nondecreasing in $r=|x|$, and cover
the harmonic potential. We compare the slope arguments after
Theorem~\ref{thm:quartic-main}, following the numbering in the cited
author version of \cite{fik}.

\par To pass from stability of the minimizing set to that of a single
phase orbit, we ask whether the positive minimizer is unique at each
prescribed mass~\cite{dovetta,hajaiejsong,ntv,caoyanyu}. For each fixed
$\omega>-2$, Hirose and Ohta~\cite[Theorem~1.3(i)]{hiroseohta} proved
uniqueness of the positive solution of \eqref{eq:stationary}.
\par At prescribed mass, Guo, Wang, Zeng and Zhou~\cite[Corollary~1.1]{guowzz}
proved uniqueness of positive minimizers for all sufficiently small masses
and for almost every $m\in(0,m_q)$. Their radial monotonicity assumptions
hold for both $V(r)=r^2$ and $V(r)=r^2+\eps r^4$ with $\eps>0$.
Guo, Lin and Wei~\cite{guolinwei} proved uniqueness near $m_q$ for $C^2$
confining homogeneous potentials of degree at least two, provided that
$y\mapsto\int V(x+y)q(x)^2\dd$ has a unique nondegenerate critical point.
The harmonic trap satisfies this condition since the integral equals
$\int |x|^2q(x)^2\dd+m_q|y|^2$. The mixed trap is not homogeneous.
In the unit-mass formulation of \cite{guolinwei,guowzz},
$u=Q_m/\sqrt m$, $a=m$, $a^*=m_q$ and $\mu_{\chem}=-\omega_m$.
Almost-everywhere uniqueness leaves open the possibility of exceptional
masses and does not imply strict positivity of the mass derivative.

\par For the mass-critical problem on a ball with Dirichlet boundary
conditions, Noris, Tavares and Verzini~\cite{ntv} proved uniqueness of
positive normalized solutions throughout the admissible mass range and,
under their local existence and uniqueness hypothesis, orbital stability
of the positive branch. Stanislavova and Stefanov~\cite{stanislavova}
studied normalized ground states in the strictly mass-subcritical case.
Cao, Yan and Yu~\cite{caoyanyu} obtained degree-counting results for positive normalized solutions on unbounded
planar domains with holes and proved nonexistence for the harmonic trap
on $\R^2$ at and above the critical coupling.
\par For equations with a potential, Hajaiej and Song~\cite[Theorem~3.1]{hajaiejsong}
assume a global $C^1$ branch of positive, radially decreasing solutions
of Morse index one and the center condition $\partial_\lambda u_\lambda(0)<0$,
equivalently $\partial_\omega Q_\omega(0)>0$ for $\lambda=-\omega$.
Their Theorem~3.5(i) also requires that the branch contain every positive
solution. For $N=2$ and $f(r,t)=t^3$, the expression in (f2) vanishes
identically and hence is not strictly increasing in $t$. Our proof
requires neither strict increase in (f2) nor a sign condition at the origin.

\par We define the energy space
\begin{equation}
H=\Bigl\{u\in H^1(\R^2;\mathbb C):\ \int_{\R^2}|x|^2|u|^2\dd<\infty\Bigr\},
\label{eq:space}
\end{equation}
with norm, mass and energy given by
\begin{align}
\|u\|_H^2 &= \int_{\R^2}\bigl(|\nabla u|^2+|u|^2+|x|^2|u|^2\bigr)\,\dd, \notag \\
M(u) &= \int_{\R^2}|u|^2\,\dd, \qquad E(u)=\int_{\R^2}\Bigl(|\nabla u|^2+|x|^2|u|^2-\tfrac12|u|^4\Bigr)\,\dd . \label{eq:energy}
\end{align}
For $0<m<m_q$, consider
\begin{equation}
d_m=\inf\{E(u):\ u\in H,\ M(u)=m\},
\qquad
S_m=\{u\in H:\ M(u)=m,\ E(u)=d_m\}.
\label{eq:dm}
\end{equation}
The set $S_m$ contains a positive minimizer. Until uniqueness is proved,
$Q_m$ denotes any such minimizer and $\omega_m$ its Lagrange multiplier.
All uniqueness statements below concern positive solutions. Complex
energy minimizers are identified up to a constant phase.

\par To pass from frequency to mass, we first establish the strict
monotonicity of $M(Q_\omega)$ on the whole frequency interval and
determine its two endpoint limits.

\begin{theorem}
\label{thm:main}
For each $\omega>-2$, let $Q_\omega$ be the unique positive solution of
\eqref{eq:stationary}. Then $\omega\mapsto Q_\omega$ is a $C^1$ map into the
real radial subspace of $H$, and
\begin{equation}
f(\omega):=M(Q_\omega),
\qquad
f'(\omega)=2\int Q_\omega\,\partial_\omega Q_\omega\dd>0
\qquad\text{for every }\omega>-2 .
\label{eq:harmonic-slope}
\end{equation}
Moreover,
\begin{equation}
\lim_{\omega\downarrow-2}f(\omega)=0,
\qquad
\lim_{\omega\to\infty}f(\omega)=m_q .
\label{eq:harmonic-range}
\end{equation}
Consequently, $f$ is a $C^1$ diffeomorphism from $(-2,\infty)$ onto
$(0,m_q)$.
\end{theorem}

\par By Theorem~\ref{thm:main}, we may parametrize the positive solutions
by their mass. Let $\mu$ denote the set of all Lagrange multipliers of
positive minimizers of \eqref{eq:dm} as $m$ ranges over $(0,m_q)$, and set
\[
\omega_q=\sup\{\omega>-2:\ M(Q_\omega)<m_q\}.
\]

\begin{theorem}
\label{thm:normalized}
For every $0<m<m_q$, the problem \eqref{eq:dm} has exactly one positive
minimizer $Q_m$. This $Q_m$ is the unique positive solution of
\eqref{eq:stationary} of mass $m$ when the frequency is also unknown.
Moreover,
\begin{equation}
S_m=\{e^{i\theta}Q_m:\ \theta\in\R\}.
\label{eq:orbit}
\end{equation}
Its multiplier is $\omega_m=f^{-1}(m)$, and
\[
Q_m=Q_{\omega_m},
\qquad
\frac{d\omega_m}{dm}=\frac{1}{f'(\omega_m)}>0,
\qquad
\mu=(-2,\infty),
\qquad
\omega_q=\infty .
\]
Conversely, every positive solution $Q_\omega$ ($\omega>-2$) minimizes $E$
at its own mass: $E(Q_\omega)=d_{M(Q_\omega)}$.
\end{theorem}

\par Since $Q_m=Q_{\omega_m}$ with $\omega_m=f^{-1}(m)$, the multiplier
relation and the strict positivity of $f'$ yield the following regularity
and concavity properties of the constrained energy.
\begin{corollary}
\label{cor:energy}
The function $m\mapsto d_m$ belongs to $C^2((0,m_q))$ and satisfies
\begin{equation}
\frac{d}{dm}d_m=-\omega_m,
\qquad
\frac{d^2}{dm^2}d_m=-\frac{1}{f'(\omega_m)}<0 .
\label{eq:energycurve}
\end{equation}
Furthermore,
\[
\lim_{m\downarrow0}\frac{d_m}{m}=2,
\qquad
\lim_{m\uparrow m_q}d_m=0 .
\]
\end{corollary}

\par By Theorem~\ref{thm:normalized}, $S_m$ consists of a single phase
orbit. The orbital stability of the minimizing set~\cite{zhang00}
thus yields that of the corresponding standing wave.
\begin{theorem}[Orbital stability]
\label{thm:stability}
For each $0<m<m_q$, the standing wave $e^{i\omega_mt}Q_m$ is orbitally
stable in $H$: for every $\eps>0$ there exists $\delta>0$ such that, if
\[
\varphi_0\in H,
\qquad
\inf_{\theta\in\R}\|\varphi_0-e^{i\theta}Q_m\|_H<\delta,
\]
the solution of \eqref{eq:gp} with initial datum $\varphi_0$ exists globally
and obeys
\[
\sup_{t\ge0}\ \inf_{\theta\in\R}\|\varphi(t)-e^{i\theta}Q_m\|_H<\eps .
\]
In particular, every positive standing wave with frequency $\omega>-2$ is
orbitally stable.
\end{theorem}

\subsection{The quartic trap family}

We next consider a nonhomogeneous family of traps. For any fixed
$\eps>0$, let
\begin{equation}
V_\eps(x)=|x|^2+\eps|x|^4,
\qquad
H_\eps=\Bigl\{u\in H^1(\R^2;\mathbb C):\ \int V_\eps|u|^2\dd<\infty\Bigr\},
\label{eq:quartic-def}
\end{equation}
\begin{equation}
E_\eps(u)=\int\Bigl(|\nabla u|^2+V_\eps|u|^2-\tfrac12|u|^4\Bigr)\dd,
\qquad
d_{m,\eps}=\inf_{M(u)=m}E_\eps(u).
\label{eq:quartic-energy-intro}
\end{equation}
Here and below the infimum is over $H_\eps$, and $S_{m,\eps}$ denotes its
minimizing set. Let $\lambda_0(\eps)$ be the lowest eigenvalue of
$-\Delta+V_\eps$. The stationary equation now is
\begin{equation}
-\Delta Q+V_\eps Q+\omega Q-Q^3=0,
\qquad Q\in H_\eps,\ Q>0 .
\label{eq:quartic-stationary}
\end{equation}
The admissible frequency interval is $(-\lambda_0(\eps),\infty)$.
We consider only the stationary problem for the quartic trap. The orbital
stability assertion of Theorem~\ref{thm:stability} concerns the harmonic
evolution \eqref{eq:gp}.

\par For rotating anharmonic traps of the form
$\omega_{\mathrm{trap}}(|x|^2+k|x|^4)$, Guo, Li and Luo~\cite{guoliluo}
obtained refined ground-state expansions and proved the absence of
vortices in expanding regions near collapse under suitable relations
between the trap and rotation parameters.
\par For the nonrotating problem \eqref{eq:quartic-stationary}, we prove
that the mass derivative is strictly positive at every admissible
frequency for each $\eps>0$. This yields uniqueness at every subcritical
mass and rules out the exceptional masses left open in~\cite{guowzz}.

\begin{theorem}
\label{thm:quartic-main}
Fix any $\eps>0$. Equation \eqref{eq:quartic-stationary} has a positive
solution if and only if $\omega>-\lambda_0(\eps)$. For each such frequency
the positive solution $Q_{\omega,\eps}$ is unique, radial about the origin,
and strictly decreasing in $r>0$. The following assertions hold.

\textup{(i)} The branch is $C^1$ into the real radial subspace of $H_\eps$.
The real linearized operator
\[
H_{\omega,\eps}=-\Delta+V_\eps+\omega-3Q_{\omega,\eps}^2
\]
has trivial kernel on the real form space, and has Morse index one.

\textup{(ii)} Set
\(f_\eps(\omega):=M(Q_{\omega,\eps})=\int Q_{\omega,\eps}^2\dd\) for
\(\omega>-\lambda_0(\eps)\). The mass map satisfies
\begin{equation}
f'_\eps(\omega)=\frac{d}{d\omega}\int Q_{\omega,\eps}^2\dd>0
\qquad\text{for every }\omega>-\lambda_0(\eps),
\label{eq:slope}
\end{equation}
and
\begin{equation}
\lim_{\omega\downarrow-\lambda_0(\eps)}f_\eps(\omega)=0,
\qquad
\lim_{\omega\to\infty}f_\eps(\omega)=m_q .
\label{eq:range}
\end{equation}
Thus $f_\eps$ is a $C^1$ diffeomorphism from $(-\lambda_0(\eps),\infty)$
onto $(0,m_q)$.

\textup{(iii)} For every $m\in(0,m_q)$ there is exactly one positive
normalized stationary solution. Its multiplier is
$\omega_{m,\eps}=f_\eps^{-1}(m)$, and
\[
S_{m,\eps}=\{e^{i\theta}Q_{\omega_{m,\eps},\eps}:\ \theta\in\R\}.
\]
Every positive fixed-frequency solution minimizes $E_\eps$ at its own mass.
There is no positive finite-energy stationary solution of mass $m\ge m_q$.

\textup{(iv)} The constrained energy belongs to $C^2((0,m_q))$ and
\[
\frac{d}{dm}d_{m,\eps}=-\omega_{m,\eps},
\qquad
\frac{d^2}{dm^2}d_{m,\eps}=-\frac{1}{f'_\eps(\omega_{m,\eps})}<0 .
\]
Moreover $d_{m,\eps}/m\to\lambda_0(\eps)$ as $m\downarrow0$ and
$d_{m,\eps}\to0$ as $m\uparrow m_q$.
\end{theorem}

The proof is given in Section~\ref{sec:quartic-extension} and
Appendix~\ref{app:quartic-fukaya}. The trivial real kernel in (i) is
distinct from the phase direction $iQ_{\omega,\eps}$ in the full complex
Hessian.

\par We briefly describe the proof of strict mass monotonicity for both
traps. As in Fukaya, Ikeda and Kikuchi~\cite{fik}, let $u=Q/\|Q\|_2$,
where $Q$ denotes either positive profile. For $p=3$ the nonlinear
coefficient $\|Q\|_2^{p-1}$ equals $M(Q)$. If the mass derivative
vanishes, then $\partial_\omega u=(\partial_\omega Q)/\|Q\|_2$.
For $d=2$ and $p=3$, the identities in Lemmas~\ref{lem:core-moments}
and~\ref{lem:quartic-moments} correspond to (6.1), (6.3) and (6.10)
of \cite{fik} and take the form
\[
 \int u\,\partial_\omega u\dd=0,\qquad
 M(Q)\int u^3\partial_\omega u\dd=\tfrac12,\qquad
 \int(2V+rV')u\,\partial_\omega u\dd=0.
\]
As in \cite[Lemma~6.4]{fik}, the Morse index argument shows that
$\{r>0:\partial_\omega u(r)>0\}$ is a single interval. In one dimension
a nonpositive slope implies $\partial_\omega u(0)>0$~\cite[Lemma~6.5]{fik}.
As observed in \cite{fik}, the term $(d-1)u'(r)\partial_\omega u(r)/r^2$
obstructs this argument in higher dimensions.

\par In dimension two we prove that $Q^2$ is strictly convex as a function
of the dilation weight $2V+rV'$, which equals $4r^2$ for the harmonic trap
and $4r^2+6\eps r^4$ for the quartic trap. If the positivity interval
has two finite positive endpoints, we subtract from $Q^2$ the secant line
determined by its endpoint values in this variable. The two vanishing
moments eliminate the contribution of the secant. Strict convexity then
gives $\int Q^3\partial_\omega Q\dd<0$, contrary to the positive cubic moment.
The remaining cases follow directly from the vanishing moments. Thus we
exclude zero slope without prescribing the sign of $\partial_\omega Q(0)$.
For the free double-power problem, Song and Zou~\cite{songzou} also use
the positivity interval and complete the sign-change argument by means
of the Laplace transform and Rolle's theorem.
\par Comparing constrained minimizers at different masses gives the sign
of the mass derivative. Energy estimates at the endpoints yield the full
mass range.

\par The paper is organized as follows. In Section~2, we prove the
existence of constrained minimizers. In Section~3, we use the Nehari
characterization of $Q_\omega$ to show that the linearized operator has
Morse index one. Section~4 is devoted to strict
mass monotonicity, the endpoint limits and their consequences for
normalized uniqueness and the constrained energy. In Section~5, we prove
orbital stability for the harmonic trap. In Section~6, we extend the
stationary results to the quartic family. Appendix~A treats harmonic
nondegeneracy, and Appendix~B treats uniqueness and nondegeneracy for
the quartic trap.

\section{Preliminary Results}
\label{sec:preliminaries}

We use the energy space, energy, mass, and constrained minimum defined in
Section~1. Unless otherwise indicated, integrals are over $\mathbb R^2$.
For variational derivatives, the complex space $H$ is regarded as a real
Hilbert space. We denote its subspace of real-valued functions by
$H_{\mathbb R}$ and the radial subspace of $H_{\mathbb R}$ by
$H_{\mathrm{rad},\mathbb R}$. We define the following functionals
\begin{align}
 N_\omega(u)&=\int\bigl(|\nabla u|^2+|x|^2|u|^2
                         +\omega|u|^2-|u|^4\bigr)\,dx,
                         \label{eq:nehari-functional}\\
 P(u)&=\int\left(|\nabla u|^2-|x|^2|u|^2-\frac12|u|^4\right)\,dx.
                         \label{eq:pohozaev-functional}
\end{align}
Let $S_m$ denote the set of mass-constrained minimizers and
$S_\omega(u)$ for the action of $u$ at frequency $\omega$. We also set
\begin{equation}\label{eq:action-nehari-definitions}
 S_\omega(u)=E(u)+\omega M(u),\qquad
 \mathcal N_\omega=\{u\in H\setminus\{0\}:N_\omega(u)=0\}.
\end{equation}

The sharp Gagliardo--Nirenberg inequality~\cite{weinstein83} is
\begin{equation}\label{eq:sharp-gn}
 \int|u|^4\,dx\le\frac{2M(u)}{m_q}\int|\nabla u|^2\,dx,
 \qquad u\in H^1(\mathbb R^2).
\end{equation}
By the diamagnetic
inequality, the same inequality applies to complex functions. From integration by parts and the Cauchy--Schwarz inequality, we have
\begin{equation}\label{eq:uncertainty}
 M(u)^2\le
 \left(\int|\nabla u|^2\,dx\right)
 \left(\int|x|^2|u|^2\,dx\right),\qquad u\in H.
\end{equation}
Indeed, $M(u)=-\operatorname{Re}\int x\cdot\nabla u\,\overline u\,dx$;
one first proves this identity for compactly supported smooth functions
and then uses density in $H$ (cut off at infinity and then mollify on a bounded set). In particular,
\begin{equation}\label{eq:coercivity}
 E(u)\ge
 \left(1-\frac{M(u)}{m_q}\right)\int|\nabla u|^2\,dx
       +\int|x|^2|u|^2\,dx.
\end{equation}

\begin{lemma}\label{lemma:compact-embedding}
For every $2\le p<\infty$, the embedding $H\hookrightarrow L^p(\mathbb R^2)$
is compact.
\end{lemma}
\begin{proof}
Let \((u_n)\) be bounded in \(H\). Local Rellich compactness gives a
subsequence converging strongly in \(L^2\) on every ball. The uniform bound
\[
 \int_{|x|>R}|u_n|^2\,dx
 \le R^{-2}\int|x|^2|u_n|^2\,dx
\]
then yields strong convergence in \(L^2(\mathbb R^2)\). For every finite
\(r\ge2\), the two-dimensional Sobolev embeddings give a uniform bound in
\(L^r\). If \(p>2\), choose \(r>p\); interpolation between \(L^2\) and
\(L^r\) gives strong convergence in \(L^p\). Thus the embedding is compact
for every \(2\le p<\infty\).
\par
\end{proof}

\begin{proposition}
\label{prop:fixed-frequency}
For each $\omega>-2$, equation~\eqref{eq:stationary} has a unique positive
solution $Q_\omega\in H$. It is smooth, radial about the origin, and satisfies
\begin{equation}\label{eq:gaussian-decay}
 \lim_{r\to\infty}r^{(\omega+2)/2}e^{r^2/2}Q_\omega(r)
       \in(0,\infty).
\end{equation}
Conversely, a positive $H$ solution can exist only if $\omega>-2$.
\end{proposition}
\begin{proof}
In the notation of Hirose--Ohta~\cite{hiroseohta}, take $n=2$,
$p=3$ and $\lambda=\omega>-2$. Existence and uniqueness follow from
Theorem~1.3(i) in \cite{hiroseohta}. Radial symmetry is recalled on p.~68, and from equation~(1.5) of Theorem~1.1(b) in \cite{hiroseohta}, we can obtain \eqref{eq:gaussian-decay}.
For any positive weak solution $Q\in H$, the local Sobolev embeddings
in dimension two imply that the right-hand side of the equation
\[
-\Delta Q=Q^{3}-(|x|^{2}+\omega)Q
\]
lies in \(L^{p}_{\mathrm{loc}}\) for every $1<p<\infty$. Elliptic
regularity yields \(Q\in W^{2,p}_{\mathrm{loc}}\); choosing \(p>2\) yields
continuity, and bootstrapping yields smoothness.
\par For the converse, let $Q$ be a positive solution at any real frequency $\omega$. Take the harmonic oscillator ground state $g_0(x)=e^{-|x|^2/2}$.
We first verify that \((-\Delta+|x|^2)g_0=2g_0\):
\[
\nabla g_0=-xg_0,\qquad
\Delta g_0=\operatorname{div}(-xg_0)=-2g_0+|x|^2g_0.
\]
Hence $-\Delta g_0+|x|^2g_0=2g_0.$ Then using \(g_0\) as a test function in \eqref{eq:stationary}, we obtain
\[
\int \bigl(\nabla Q\cdot\nabla g_0+|x|^2Qg_0\bigr)\,dx
+\omega\int Qg_0\,dx=\int Q^3g_0\,dx.
\]
By using \(Q\) as a test function in the eigenvalue equation for \(g_0\), we have
\[
\int \bigl(\nabla Q\cdot\nabla g_0+|x|^2Qg_0\bigr)\,dx
=2\int Qg_0\,dx.
\]
By subtracting the second identity from the first, we have
\[
(\omega+2)\int Qg_0\,dx
=
\int Q^3g_0\,dx>0.
\]
Since \(\int Qg_0\,dx>0\), it necessarily follows that \(\omega>-2\).
\end{proof}
\par The strict radial decrease needed below will be established by rearrangement
and the radial equation. Real radial nondegeneracy is
verified independently in Appendix~\ref{app:radial-nondegeneracy}. It does not follow merely
from uniqueness.

\begin{proposition}\label{prop:mass-existence}
For every $0<m<m_q$, the minimum $d_m$ is attained, and it has a positive
minimizer $Q_m$. Each such minimizer has a Lagrange multiplier
$\omega_m>-2$ and satisfies
\begin{equation}\label{eq:mass-minimizer-identities}
 M(Q_m)=m,\quad E(Q_m)=d_m,\quad
 N_{\omega_m}(Q_m)=P(Q_m)=0,
\end{equation}
as well as equation~\eqref{eq:stationary} with $\omega=\omega_m$.
At this stage neither the minimizer nor its multiplier is assumed unique.
\end{proposition}
\begin{proof}
On the constraint $M(u)=m$, estimate~\eqref{eq:coercivity} controls every
minimizing sequence in $H$. By
Lemma~\ref{lemma:compact-embedding}, we take a subsequence $u_{n}$ such that
$u_n\rightharpoonup u$ in $H$ and $u_n\to u$ in $L^2\cap L^4$. Then $M(u)=m$, and by the weak lower
semicontinuity of the two quadratic terms, we have $E(u)\le d_m$. Since $M(u)=m$, the definition of $d_m$ yields $d_m\le E(u)$. Thus $u$ is a minimizer.
\par From the diamagnetic inequality $ |\nabla|u|| \leq |\nabla u| $, we have \(E(|u|)\leq E(u)=d_m\) and \(M(|u|)=m\). Hence $|u|$ is also a minimizer. Since $M'(|u|)[|u|]=2m>0$, the Lagrange multiplier theorem applies, and there exists a real number $\omega_m$ such that $Q_m=|u|$ satisfies $E'(Q_m)+\omega_m M'(Q_m)=0$. Testing in real directions yields $-\Delta Q_m+(|x|^2+\omega_m)Q_m=Q_m^3$ weakly.
\par By local regularity and the strong maximum principle, it follows that $Q_m>0$. The same argument applies to any nonnegative minimizer.
By Proposition~\ref{prop:fixed-frequency}, we have $\omega_m>-2$. Testing the stationary equation by $Q_m$, there holds
$N_{\omega_m}(Q_m)=0$.
\par Let $u_\lambda(x)=\lambda Q_m(\lambda x)$. Then $M(u_{\lambda})= m$, and
\[
 E(u_\lambda)=\lambda^2
       \left(\int|\nabla Q_m|^2\,dx-\frac12\int Q_m^4\,dx\right)
       +\lambda^{-2}\int|x|^2Q_m^2\,dx.
\]
This is a smooth scalar-valued function of \(\lambda\), and it attains its minimum at \(\lambda=1\), since \(u_1=Q_m\) is the energy-minimizing point at the same mass. Hence $
\left.\frac{d}{d\lambda}\right|_{\lambda=1}E(u_\lambda)=0.$ It follows that
\[
2\left(
\int|\nabla Q_m|^2-\frac{1}{2}\int Q_m^4
\right)-2\int|x|^2Q_m^2=0.
\]
So we have $P(Q_m)=0$.
\end{proof}

This existence result is standard; see Zhang~\cite{zhang00}. The proof
above uses neither mass monotonicity nor normalized uniqueness.
\par By Zhang~\cite{zhang00} and Carles~\cite{carles},
the Cauchy problem~\eqref{eq:gp} is locally well posed in
$H$, preserves $M$ and $E$, and has the usual continuation criterion in
the $H$ norm. In Carles's equation~(1.1), choose dimension two,
trap frequency $1$ and nonlinear coefficient $-1/2$. Then
$\varphi(t,x)=u(2t,x)$ satisfies \eqref{eq:gp}, and our energy is twice
the sum of the two conserved energy components in that corollary.
For initial mass less than $m_q$,
conservation and~\eqref{eq:coercivity} control the $H$ norm uniformly on the
maximal interval of existence. Hence the solution is global. This is the
only dynamical input needed in Section~\ref{sec:orbital-stability}.

\section{Nehari minimization and the linearized operator}
\label{sec:variational-structure}

Throughout this section, integrals without a specified domain are taken over
$\mathbb{R}^{2}$. We retain the functionals $E$, $M$, $N_\omega$, and $P$ fixed
in Sections~1--2, together with the notation $S_\omega$ and
$\mathcal N_\omega$ from Section~2.
The normalization of the action is the same as that of $E$;
in particular, $S_\omega'(u)[u]=2N_\omega(u)$.

For $0<m<m_q$, choose any positive minimizer $Q_m$ and its multiplier
$\omega_m$. Proposition~\ref{prop:mass-existence} yields the stationary
equation and the identities
\begin{equation}
 M(Q_m)=m,\quad E(Q_m)=d_m,\quad
 N_{\omega_m}(Q_m)=P(Q_m)=0,\quad \omega_m>-2.
 \label{eq:core-frequency-necessary}
\end{equation}
Neither the minimizer nor its multiplier is assumed unique at this stage.
\par Recall from Proposition~\ref{prop:fixed-frequency} that for every $\omega>-2$,
equation~\eqref{eq:stationary} has a unique positive solution $Q_\omega$, which is
radial about the origin. This concerns a prescribed frequency and
does not assert uniqueness under a prescribed mass constraint.

\begin{proposition}
\label{prop:core-nehari}
For every $\omega>-2$, $Q_\omega$ attains
$\inf_{u\in\mathcal N_\omega}S_\omega(u)$. The real linearized operator
\begin{equation}
 H_\omega=-\Delta+|x|^2+\omega-3Q_\omega^2
 \label{eq:core-linearized}
\end{equation}
has quadratic form negative index exactly one on the real radial subspace
of $H$. In addition, $Q_\omega'(r)<0$ for every $r>0$.
\end{proposition}

\begin{proof}
For this section and the next, define
\[
 A_\omega(u)=\int\bigl(|\nabla u|^2+|x|^2|u|^2+\omega|u|^2\bigr)\,dx,
 \qquad C(u)=\int|u|^4\,dx.
\]
From \eqref{eq:uncertainty} and the arithmetic--geometric mean inequality, we have
\[
\int\left(|\nabla u|^2+|x|^2|u|^2\right)dx
\geq 2\left(\int|\nabla u|^2\right)^{1/2}
\left(\int|x|^2|u|^2\right)^{1/2}\geq 2M(u).
\]
If \(\omega\geq0\), then
  \[
  A_{\omega}(u)
  \geq
  \int\left(|\nabla u|^2+|x|^2|u|^2\right)dx.
  \]
If \(-2<\omega<0\), then
  \[
  \begin{aligned}
  A_{\omega}(u)
  &=
  \int\left(|\nabla u|^2+|x|^2|u|^2\right)dx+\omega M(u)\\
  &\geq
  \int\left(|\nabla u|^2+|x|^2|u|^2\right)dx
  +
  \frac{\omega}{2}
  \int\left(|\nabla u|^2+|x|^2|u|^2\right)dx\\
  &=
  \left(1+\frac{\omega}{2}\right)
  \int\left(|\nabla u|^2+|x|^2|u|^2\right)dx.
  \end{aligned}
  \]
Combining these estimates, we obtain
\begin{align}
 A_\omega(u)
 &\ge\min\{1,1+\omega/2\}
       \int\bigl(|\nabla u|^2+|x|^2|u|^2\bigr)\,dx
 \ge c_\omega\|u\|_H^2,
 \label{eq:core-coercivity}
\end{align}
where $c_\omega=\tfrac23\min\{1,1+\omega/2\}>0$ since $\|u\|_H^2\le\tfrac32\int (|\nabla u|^2+|x|^2|u|^2)\,dx$. When $\omega$ ranges over a
compact subinterval of $(-2,\infty)$, $c_\omega>0$ can be chosen uniformly.
\par Let
\[
k_{\omega}=\inf\left\{A_{\omega}(w):\,w\in H,\ C(w)=1\right\}.
\]
By \eqref{eq:core-coercivity} and the continuous embedding
\(H\hookrightarrow L^4\), we have \(k_{\omega}>0\). A fixed test function
gives a finite upper bound, and every minimizing sequence is bounded in
\(H\). By Lemma~\ref{lemma:compact-embedding}, a subsequence converges weakly in \(H\) and strongly in \(L^4\) to some \(w\); therefore, \(C(w)=1\). Since \(A_{\omega}\) is the square of an equivalent norm, it is weakly lower semicontinuous. Consequently,
\[
A_{\omega}(w)\leq\liminf_{n\to\infty}A_{\omega}(w_n)=k_{\omega},
\]
which implies \(A_{\omega}(w)=k_{\omega}\). Thus, the minimum is attained.
\par For every nonzero $w\in H$, $tw\in\mathcal N_\omega$ with $t>0$ if and only if $t^2A_\omega(w)=t^4C(w)$. The unique such $t$ and the corresponding action satisfy
\begin{equation}
 t^2=\frac{A_\omega(w)}{C(w)},\qquad
 S_\omega(tw)=\frac{A_\omega(w)^2}{2C(w)}.
 \label{eq:core-nehari-projection}
\end{equation}
\par Since
\[
 \frac{A_\omega(w)}{\sqrt{C(w)}}
   =A_\omega\bigl(w/C(w)^{1/4}\bigr),
\]
 a minimizer defining \(k_{\omega}\) attains the Nehari infimum \(k_{\omega}^{2}/2\) after this projection. Taking the modulus does not increase the quadratic form and preserves
$C$, so we may choose a nonnegative minimizer.
\par We verify that the Nehari constraint is natural. At every
$u\in\mathcal N_\omega$,
\[
 N_\omega'(u)[u]=2A_\omega(u)-4C(u)=-2C(u)<0.
\]
Thus, \(\mathcal{N}_{\omega}\) is a regular hypersurface. Suppose that \(u\) is a constrained minimizer. From the Lagrange multiplier theorem, we have
\[
S_{\omega}'(u)=\eta N_{\omega}'(u).
\]
Applying both sides to \(u\), we obtain
\[
S_{\omega}'(u)[u]=2N_{\omega}(u)=0,
\qquad
N_{\omega}'(u)[u]=-2C(u)\neq0.
\]
Hence \(\eta=0\), and therefore \(S_{\omega}'(u)=0\).

\par Let $w\ge0$ be any minimizer defining $k_\omega$. Since $C(w)=1$,
its projection in \eqref{eq:core-nehari-projection} is
\[
 U=\sqrt{k_\omega}\,w,\qquad A_\omega(U)=C(U)=k_\omega^2,\qquad
 S_\omega(U)=k_\omega^2/2.
\]
From the preceding argument, we have $S_\omega'(U)=0$. Thus $U$ solves
$-\Delta U+(|x|^2+\omega)U=U^3$. Since $U\ge0$ and $U\not\equiv0$,
by the elliptic regularity and the strong maximum principle, we have $U>0$.
Proposition~\ref{prop:fixed-frequency} now yields $U=Q_\omega$.

\par For real \(h\in H\), set
\[
\mathfrak q_{\omega}(h)=\langle H_{\omega}h,h\rangle=\int\left(
|\nabla h|^2+\left(|x|^2+\omega-3Q_{\omega}^2\right)h^2
\right)dx.
\]
From \eqref{eq:stationary}, we have
\[
N_{\omega}'(Q_{\omega})[h]=-2\int Q_\omega^3h\,dx.
\]
As shown above, $Q_\omega$ minimizes $S_\omega$ also on $\mathcal N_\omega\cap H_{\mathbb R}$. The second-order necessary condition gives \(\mathfrak q_{\omega}(h)\geq0\) on the codimension-one tangent space
\[
T=\left\{h\in H_{\mathbb{R}}:\int Q_{\omega}^{3}h\,dx=0
\right\}.
\]
Here $S_\omega'(Q_\omega)=0$ and $S_\omega''(Q_\omega)[h,h]
=2\mathfrak q_\omega(h)$, so there is no nonzero multiplier term in this
second variation. Indeed, for $h\in T$ and small $\tau$,
the projection of $Q_\omega+\tau h$ has amplitude
$t(\tau)=[A_\omega(Q_\omega+\tau h)/C(Q_\omega+\tau h)]^{1/2}$.
We have $t(0)=1$ and $2C(Q_\omega)t'(0)=N_\omega'(Q_\omega)[h]=0$.
The projected curve therefore has velocity $h$ at zero, and twice
differentiating its action yields the asserted inequality. Every two-dimensional negative definite subspace would
intersect this tangent space nontrivially, which is impossible. The negative
index is at most one. On the other hand,
\begin{equation}
 H_\omega Q_\omega=-2Q_\omega^3,\qquad
 \mathfrak q_\omega(Q_\omega)=-2\int Q_\omega^4\,dx<0.
 \label{eq:core-negative-direction}
\end{equation}
Since $Q_\omega$ is radial, it follows that the negative index on both $H_{\mathbb R}$ and $H_{\mathrm{rad},\mathbb R}$ is
exactly one.
\par Let \(w^{*}\) be the symmetric decreasing rearrangement of the nonnegative minimizer defining \(k_{\omega}\). Rearrangement preserves $M$ and $C$, and does
not increase either the Dirichlet integral or the harmonic potential integral.
Hence \(w^{*}\) is still a minimizer. Applying the preceding identification to $w^*$, we have $Q_\omega=\sqrt{k_\omega}\,w^*$. Since the factor is positive, we can obtain
\(Q_{\omega}'\leq0\).
\par Let $Q=Q_\omega$, and \(z=-Q_{\omega}'\geq0\). Differentiating the radial equation
\[
-Q''-\frac{1}{r}Q'+(r^2+\omega)Q-Q^3=0
\]
with respect to \(r\), we have
\[
-Q'''-\frac{Q''}{r}+\frac{Q'}{r^2}
+2rQ+(r^2+\omega)Q'-3Q^2Q'=0.
\]
By substituting \(Q'=-z\), \(Q''=-z'\), and \(Q'''=-z''\), and rearranging, we obtain
\[
\left[-\frac{d^2}{dr^2}-\frac{1}{r}\frac{d}{dr}+\frac{1}{r^2}+r^2+\omega-3Q_{\omega}^2
\right]z=2rQ_{\omega}>0,\qquad r>0.
\]
Suppose that there exists \(r_0>0\) such that \(z(r_0)=0\). Since \(z\geq0\), \(r_0\) is a local minimum point of \(z\); hence \(z'(r_0)=0\) and \(z''(r_0)\geq0\). At \(r_0\), the left-hand side equals
\[
-z''(r_0)-\frac{1}{r_0}z'(r_0)+\frac{1}{r_0^2}z(r_0)+(r_0^2+\omega-3Q^2)z(r_0)=-z''(r_0)\leq0,
\]
which contradicts the positive right-hand side \(2r_0Q_{\omega}(r_0)>0\). Therefore, \(z>0\), which means that
\[Q_{\omega}'(r)<0\qquad\text{for }r>0.\]

\end{proof}

\section{Strict mass monotonicity on the full frequency interval}
\label{sec:full-frequency-monotonicity}

We first prove that the positive solution branch is
of class $C^1$ and that the mass derivative never vanishes. We then
determine its sign by comparing constrained minimizers at different
masses. Energy estimates at the two endpoints give the range of the
mass map. Uniqueness at prescribed mass follows from the injectivity
of this map and uniqueness at fixed frequency.

\subsection{Continuity and differentiability of the positive solution branch}
In Appendix~\ref{app:radial-nondegeneracy}, by the general criterion of
Fukaya~\cite{fukaya}, we verify the real radial nondegeneracy:
\begin{equation}
 \ker\bigl(H_\omega:H_{\mathrm{rad},\mathbb R}
                   \longrightarrow H_{\mathrm{rad},\mathbb R}^{*}\bigr)
 =\{0\},\qquad \omega>-2.
 \label{eq:core-radial-nondegeneracy}
\end{equation}
The appendix establishes this fact without using parameter differentiability,
mass monotonicity, or normalized uniqueness.

\begin{lemma}
\label{lem:core-branch}
The map $\omega\mapsto Q_\omega$ belongs to
$C^1((-2,\infty);H_{\mathrm{rad},\mathbb R})$. Let
$v_\omega=\partial_\omega Q_\omega$. Then
\begin{equation}
 H_\omega v_\omega=-Q_\omega,\qquad
 \frac d{d\omega}M(Q_\omega)=2\int Q_\omega v_\omega\,dx.
 \label{eq:core-branch-derivative}
\end{equation}
In particular, this mass derivative is continuous.
\end{lemma}

\begin{proof}
We first prove continuity of the actual positive solution map. Let
$w_\omega$ be a nonnegative minimizer in the definition of $k_\omega$ in
Proposition~\ref{prop:core-nehari}. From the projection formula, we have
$Q_\omega=\sqrt{k_\omega}\,w_\omega$. By uniqueness at fixed frequency,
it follows that $w_\omega$ is unique.
\par Let $\omega_j\to\omega_0>-2$. By using the fixed function \(w_{\omega_0}\) as a test function in the definition of \(k_{\omega_j}\), we obtain
\[
k_{\omega_j}\leq A_{\omega_j}(w_{\omega_0})\to A_{\omega_0}(w_{\omega_0})=k_{\omega_0};
\]
hence $\limsup_{j\to\infty}k_{\omega_j}\leq k_{\omega_0}$. By the uniform version of \eqref{eq:core-coercivity}, we obtain that \(w_{\omega_j}\) is bounded in \(H\). Passing to a subsequence, it follows that \(w_{\omega_j}\) converges weakly in \(H\) and strongly in \(L^4\) to some \(w\geq0\) satisfying \(C(w)=1\). Moreover,
\[
A_{\omega_0}(w_{\omega_j})-A_{\omega_j}(w_{\omega_j})
=(\omega_0-\omega_j)M(w_{\omega_j})\to0,
\]
since \(M(w_{\omega_j})\) is bounded. Consequently,
\[
k_{\omega_0}\leq A_{\omega_0}(w)\leq\liminf_{j\to\infty}k_{\omega_j}
\leq\limsup_{j\to\infty}k_{\omega_j}\leq k_{\omega_0}.
\]
All inequalities are equalities, so $w=w_{\omega_0}$ and the quadratic form
norms converge. Since $A_{\omega_0}$ is an equivalent Hilbert norm squared,
weak convergence together with convergence of these norms yields strong
convergence in $H$. Hence $Q_{\omega_j}\to Q_{\omega_0}$ in $H$.
Every subsequence has the same possible limit and the same compactness
argument applies to it; this proves continuity of the whole map.
\par Now consider the equation map
\[
 F(\omega,u)=-\Delta u+|x|^2u+\omega u-u^3:
 (-2,\infty)\times H_{\mathrm{rad},\mathbb R}
     \longrightarrow H_{\mathrm{rad},\mathbb R}^{*}.
\]
The estimate
\[
 \left|\int u_1u_2u_3h\,dx\right|
     \le\prod_{j=1}^3\|u_j\|_4\,\|h\|_4
\]
and $H\hookrightarrow L^4$ imply that $F$ is smooth, with
$D_uF(\omega,Q_\omega)=H_\omega$. By coercivity,
$T_\omega=-\Delta+|x|^2+\omega$ is an isomorphism between the real radial
form space and its dual. Multiplication by $Q_\omega^2$ is compact between
these spaces. Indeed, if $h_j\rightharpoonup h$ in $H_{\mathrm{rad},\mathbb R}$, by the compactness in $L^4$ and H\"older's inequality, we have
\[
 \|Q_\omega^2(h_j-h)\|_{H_{\mathrm{rad},\mathbb R}^*}
   \le C\|Q_\omega\|_4^2\|h_j-h\|_4\longrightarrow0.
\]
Thus $H_\omega$ is Fredholm of index zero. By
\eqref{eq:core-radial-nondegeneracy}, its kernel is trivial. Therefore it is an isomorphism.
\par The implicit function theorem yields a unique smooth local branch of solutions near each \((\omega_0,Q_{\omega_0})\). The continuity proved above ensures that
as \(\omega\) approaches \(\omega_0\), the actual positive solution \(Q_{\omega}\) lies in this locally unique neighborhood. Hence the local branch coincides with \(Q_{\omega}\) and can be patched together with the adjacent branches. 
\par By differentiating \(F(\omega,Q_{\omega})=0\) with respect to \(\omega\), we have $D_uF\cdot\partial_{\omega}Q_{\omega}+\partial_{\omega}F=0,$
which gives
$H_{\omega}v_{\omega}+Q_{\omega}=0.$
This weak identity also holds against arbitrary real test functions
in $H$. Indeed, averaging a test function over rotations preserves $H$,
and radiality leaves both sides of the pairing unchanged.
By applying the chain rule to \(M\), we have the second identity in
\eqref{eq:core-branch-derivative}, and the continuity of its right side.
\end{proof}

\begin{lemma}
\label{lem:core-convexity}
For each $\omega>-2$, set $y(s)=Q_\omega(\sqrt{s})$, $s\ge0$.
Then
\begin{equation}
 y''(s)>0,\qquad
 \frac{d^2}{ds^2}\bigl(Q_\omega(\sqrt{s})^2\bigr)>0,
 \qquad s\ge0.
 \label{eq:core-profile-convexity}
\end{equation}
\end{lemma}

\begin{proof}
For simplicity, set $a=Q_\omega(0)>0$ in this proof. Let $b(t)=Q_{\omega}(t,0)$. Since
\(Q_{\omega}\) is a smooth radial function, it follows that $b(t)$ is a smooth even function of \(t\in\mathbb R\). Taylor's theorem applied to $b$ and its first three derivatives yields
\[
 b(t)=a+c_2t^2+c_4t^4+c_6t^6+R(t),\qquad
 R^{(j)}(t)=O(|t|^{8-j})\quad(0\le j\le3).
\]
For $s=t^2>0$, set $\widetilde R(s)=R(\sqrt s)$. Repeatedly applying
$\partial_s=(2t)^{-1}\partial_t$ yields
\[
 y(s)=a+c_2s+c_4s^2+c_6s^3+\widetilde R(s),\qquad
 \widetilde R^{(j)}(s)=O(s^{4-j})\quad(0\le j\le3).
\]
Thus $y$ is $C^3$ up to $s=0$. At \(s=0\), all derivatives are right derivatives. From the same argument with Taylor polynomials of arbitrarily high
degree, we can obtain the smoothness up to $s=0$. For $s=r^2>0$, from the chain rule, we have
\[
 Q_\omega'(r)=2r y'(s),\qquad
 Q_\omega''(r)=2y'(s)+4s y''(s).
\]
By substituting into the radial equation
\[
Q_\omega''+\frac{1}{r}Q_\omega'=(r^2+\omega)Q_\omega-Q_\omega^3,
\]
we find that the left-hand side becomes
\[
2y'+4sy''+2y'=4(sy''+y').
\]
Hence
\begin{equation}
 4\bigl(sy''(s)+y'(s)\bigr)=(s+\omega-y(s)^2)y(s).
 \label{eq:core-squared-radius-ode}
\end{equation}
By Proposition~\ref{prop:core-nehari}, we have $y'(s)<0$ for $s>0$.
Letting $s\to0^+ $ in \eqref{eq:core-squared-radius-ode}, we obtain
\[
 y'(0)=\frac{a(\omega-a^2)}4\le0.
\]
If $y'(0)=0$, then $a^2=\omega$. By differentiating
\eqref{eq:core-squared-radius-ode}, we have
\begin{equation}
 4s y'''+8y''=(s+\omega-3y^2)y'+y.
 \label{eq:core-convexity-differentiated}
\end{equation}
Its value at $s=0$ would be $8y''(0)=a>0$, so $y'(s)>0$ for all
sufficiently small positive $s$, a contradiction. Hence $a^2>\omega$. Since both $\omega-a^2$ and $\omega-3a^2=(\omega-a^2)-2a^2$ are negative, we have
\begin{equation}
 8y''(0)=a+(\omega-3a^2)y'(0)
  =a\left[1+\frac{(\omega-3a^2)(\omega-a^2)}4\right]>0.
 \label{eq:core-initial-convexity}
\end{equation}
If $y''$ were not positive everywhere, continuity and
\eqref{eq:core-initial-convexity} would imply that there exists a first point
$s_0>0$ such that
$y''(s_0)=0$, while $y''(s)>0$ for $0\le s<s_0$. Therefore
$y'''(s_0)\le0$. At this point, from \eqref{eq:core-squared-radius-ode}, we have
\[
 s_0+\omega-y(s_0)^2=\frac{4y'(s_0)}{y(s_0)}<0.
\]
Consequently $s_0+\omega-3y(s_0)^2<0$. From
\eqref{eq:core-convexity-differentiated}, we have
\[
 4s_0y'''(s_0)
   =(s_0+\omega-3y(s_0)^2)y'(s_0)+y(s_0)>0,
\]
which is impossible. Thus $y''(s)>0$ for $s\ge0$. Finally,
\[
 \frac{d^2}{ds^2}\bigl(Q_\omega(\sqrt{s})^2\bigr)
       =2y'(s)^2+2y(s)y''(s)>0.
\]
\end{proof}

\begin{lemma}
\label{lem:core-moments}
Fix $\omega>-2$ and set $v=\partial_\omega Q_\omega$. Then
\begin{align}
 \int Q_\omega^3v\,dx&=\frac12M(Q_\omega)>0,
 \label{eq:core-positive-cubic-moment}
\end{align}
\begin{align}
 2\omega\int Q_\omega v\,dx
       +4\int|x|^2Q_\omega v\,dx&=0.
 \label{eq:core-dilation-moment}
\end{align}
In particular, if $\frac d{d\omega}M(Q_\omega)=0$, then
\begin{equation}
 \int Q_\omega v\,dx=0,\qquad
 \int|x|^2Q_\omega v\,dx=0,\qquad
 \int Q_\omega^3v\,dx>0.
 \label{eq:core-three-moments}
\end{equation}
\end{lemma}

\begin{proof}
From \eqref{eq:core-branch-derivative} and \eqref{eq:core-negative-direction}, we have $H_\omega v=-Q_\omega$ and $H_\omega Q_\omega=-2Q_\omega^3$. By pairing $H_\omega v$ with $Q_\omega$ and
$H_\omega Q_\omega$ with $v$, and using symmetry of the real quadratic form, we have
\[
 -\int Q_\omega^2\,dx
  =\langle H_\omega v,Q_\omega\rangle
  =\langle v,H_\omega Q_\omega\rangle
  =-2\int Q_\omega^3v\,dx.
\]
This proves \eqref{eq:core-positive-cubic-moment}.
\par Let $z=Q_\omega+x\cdot\nabla Q_\omega$ and set
$Q_\lambda(x)=\lambda Q_\omega(\lambda x)$, $\lambda>0$.
We first justify differentiation of this curve in $H$. From the Gaussian barrier estimate in
Appendix~\ref{app:radial-nondegeneracy}, we have
$Q_\omega(r)=O(e^{-r^2/4})$. From the radial equation, we can obtain
$(rQ_\omega')'=r(r^2+\omega-Q_\omega^2)Q_\omega$ is integrable at infinity.
Thus $rQ_\omega'$ has a finite limit, necessarily zero since otherwise
$\int_1^\infty |Q_\omega'|^2 r\,dr$ would diverge. Integration now gives
\[
 rQ_\omega'(r)
 =-\int_r^\infty\tau\bigl(\tau^2+\omega-Q_\omega(\tau)^2\bigr)
                 Q_\omega(\tau)\,d\tau,
\]
and hence $Q_\omega'(r)=O((r+r^{-1})e^{-r^2/4})$ as $r\to\infty$.
The radial equation also controls $Q_\omega''$ by a polynomial times a
Gaussian. Thus $z\in H$ and $|x|^2Q_\omega\in L^2$.

For $h\in H$, define $D_\lambda h(x)=\lambda h(\lambda x)$. Thus
\[
 \|D_\lambda h\|_H^2
 =\lambda^2\|\nabla h\|_2^2+\|h\|_2^2
       +\lambda^{-2}\||x|h\|_2^2.
\]
When \(\lambda\) lies in a compact subinterval of \((0,\infty)\), \(D_{\lambda}\) is uniformly bounded. From approximation by smooth compactly supported functions, we can obtain the continuity of $\lambda\mapsto D_\lambda h$ in $H$. Differentiating $D_t Q_\omega(x)$ pointwise and integrating in $t$, we have
\[
 D_\lambda Q_\omega-Q_\omega
       =\int_1^\lambda t^{-1}D_tz\,dt
       \qquad\text{in }H.
\]
Since its integrand is strongly continuous, $\int_1^\lambda t^{-1}D_tz\,dt$ is a Bochner integral in $H$. Consequently
$\lambda\mapsto Q_\lambda$ is $C^1$ as an $H$-valued curve and
\[
 \left.\frac{d}{d\lambda}Q_\lambda\right|_{\lambda=1} =z
       \qquad\text{in }H.
\]
By substituting \(Q_{\lambda}\) into the equation, and expanding the resulting mapping term by term, we have
\[
 F(\omega,Q_\lambda)
   =(\lambda-\lambda^5)|x|^2Q_\omega(\lambda x)
      +\omega(\lambda-\lambda^3)Q_\omega(\lambda x).
\]
Since
\[
 \left|\int |x|^2h k\,dx\right|
       \le\||x|h\|_2\||x|k\|_2,\qquad h,k\in H_{\mathrm{rad},\mathbb R},
\]
it follows that multiplication by $|x|^2$ is bounded from $H_{\mathrm{rad},\mathbb R}$ to $H_{\mathrm{rad},\mathbb R}^*$. Moreover $Q_\omega(\lambda\,\cdot)=\lambda^{-1}D_\lambda Q_\omega$
is continuous in $H$. At $\lambda=1$, both scalar coefficients in the
displayed expression for $F(\omega,Q_\lambda)$ vanish. Therefore, its derivative
in $H_{\mathrm{rad},\mathbb R}^*$ depends only on their derivatives, which are $-4$
and $-2\omega$, respectively. We obtain
\begin{equation}
 H_\omega z=-2\omega Q_\omega-4|x|^2Q_\omega.
 \label{eq:core-linearized-dilation}
\end{equation}
By integrating by parts, we have
\[
 \int Q_\omega z\,dx
 =\int Q_\omega^2\,dx
    +\frac12\int x\cdot\nabla(Q_\omega^2)\,dx=0.
\]
From pairing $H_\omega v=-Q_\omega$ with $z$, and using
\eqref{eq:core-linearized-dilation}, we obtain
\[
 0=-\int Q_\omega z\,dx
   =-2\omega\int Q_\omega v\,dx
       -4\int|x|^2Q_\omega v\,dx,
\]
which is \eqref{eq:core-dilation-moment}.
 \par Since $v\in H$, we have
\[
 \int|x|^2|Q_\omega v|\,dx
  \le\||x|Q_\omega\|_2\||x|v\|_2<\infty.
\]
By Cauchy--Schwarz, we have $Q_\omega v\in L^1$, and by the $L^4$ embedding, we have $Q_\omega^3v\in L^1$. Finally, from the zero slope assumption and
\eqref{eq:core-branch-derivative}, we can obtain the first equality in
\eqref{eq:core-three-moments}; from \eqref{eq:core-dilation-moment}, we have the
second equality in \eqref{eq:core-three-moments}, and from \eqref{eq:core-positive-cubic-moment}, we obtain the last inequality in \eqref{eq:core-three-moments}.
\end{proof}

\begin{lemma}
\label{lem:core-nonzero-slope}
For each $\omega>-2$,
\begin{equation}
 \frac d{d\omega}M(Q_\omega)\ne0.
 \label{eq:core-nonzero-slope}
\end{equation}
\end{lemma}

\begin{proof}
Suppose that the derivative vanishes at some \(\omega>-2\), and set \(v=\partial_{\omega}Q_{\omega}\). From Lemma~\ref{lem:core-moments}, we have \eqref{eq:core-three-moments}. By Lemma~\ref{lem:core-branch}, $v$ is real and radial.
Local elliptic regularity applied to $H_\omega v=-Q_\omega$ yields smoothness.
\par We adapt the argument for the positive set in
Fukaya, Ikeda and Kikuchi~\cite{fik}. The set $\{r>0:v(r)>0\}$ has at most one
connected component. Indeed, if it has two distinct components $I_1,I_2$, we define
$v_j(x)=v(|x|)\mathbf 1_{I_j}(|x|)$, $j=1,2$.
At each finite positive endpoint, from the continuity, it follows that zero trace on
the corresponding circle. If the interval starts at zero, the restriction
is to a ball, so no condition at the origin is needed. Gluing to zero
across the boundary circles, we have
\[
 v_j\in H^1_{\mathrm{loc}}(\mathbb R^2),\qquad
 \nabla v_j=\mathbf 1_{I_j}(|x|)\nabla v
 \quad\text{almost everywhere}.
\]
In particular,
\[
 \int\bigl(|\nabla v_j|^2+(1+|x|^2)v_j^2\bigr)\,dx
 \le\|v\|_H^2<\infty,
\]
so $v_j\in H$. If the interval is unbounded, we choose a smooth radial
cutoff $\chi_R$ equal to one on $|x|\le R$, zero on $|x|\ge2R$, and
satisfying $|\nabla\chi_R|\le C/R$. Then
\[
 \|(1-\chi_R)v_j\|_H^2
 \le C\int_{|x|>R}\bigl(|\nabla v|^2+(1+|x|^2)v^2\bigr)\,dx
      +\frac C{R^2}\int_{R<|x|<2R}v^2\,dx\longrightarrow0.
\]
Thus $v_j$ is an admissible real radial test function in all endpoint cases.
By testing the weak equation $H_\omega v=-Q_\omega$ with $v_j$, we have
\[
 \mathfrak q_\omega(v_j)
 =\langle H_\omega v,v_j\rangle
 =-\int Q_\omega v_j\,dx<0.
\]
Since $v_1v_2=\nabla v_1\cdot\nabla v_2=0$ almost everywhere, their mixed quadratic form
vanishes. Their span would therefore be a two-dimensional negative definite
subspace in the real radial space, contradicting
Proposition~\ref{prop:core-nehari}.
\par From $\int Q_\omega^3v\,dx > 0$, it follows that the positive set is
nonempty. Hence the positivity set is exactly an interval \((r_1,r_2)\), allowing $r_1=0$ or $r_2=\infty$. Moreover, we have $v>0$ within the interval
and $v\le0$ at all other positive radii. There are exactly four possibilities.
\begin{enumerate}
\item If $r_1=0$ and $r_2=\infty$, then $\int Q_\omega v\,dx>0$,
which contradicts the first equality in \eqref{eq:core-three-moments}.

\item If $r_1=0$ and $r_2<\infty$, then
\[
 \int(|x|^2-r_2^2)Q_\omega v\,dx<0.
\]
Indeed, the integrand is strictly negative for $0<|x|<r_2$ and nonpositive
outside that ball. But the first two moment equalities in
\eqref{eq:core-three-moments} make this integral zero, a contradiction.

\item If $0<r_1<\infty$ and $r_2=\infty$, then
\[
 \int(|x|^2-r_1^2)Q_\omega v\,dx>0.
\]
The integrand is strictly positive for $|x|>r_1$ and nonnegative inside.
This contradicts the first two moment equalities.

\item Suppose that $0<r_1<r_2<\infty$. Set $s_j=r_j^2$ and let
$\ell$ be the affine function through
$(s_j,Q_\omega(\sqrt{s_j})^2)$, $j=1,2$; explicitly,
\[
 \ell(s)=Q_\omega(r_1)^2
       +\frac{Q_\omega(r_2)^2-Q_\omega(r_1)^2}{s_2-s_1}(s-s_1).
\]
By the strict convexity proved in Lemma~\ref{lem:core-convexity}, we have
\[
 Q_\omega(\sqrt{s})^2-\ell(s)
 \begin{cases}
 <0,&s_1<s<s_2,\\
 >0,&0\le s<s_1\ \text{or}\ s>s_2.
 \end{cases}
\]
For the exterior inequalities, set the nearer endpoint as a strict convex
combination of $s$ and the farther endpoint, and apply strict convexity
to $Q_\omega(\sqrt{\cdot})^2-\ell$. Multiplication by $Q_\omega v$, we can obtain the
nonpositive integrand, which is strictly negative on $r_1<|x|<r_2$. Thus
\[
 \int\bigl[Q_\omega(x)^2-\ell(|x|^2)\bigr]Q_\omega v\,dx<0.
\]
Since $\ell$ is affine, the first two equalities in \eqref{eq:core-three-moments} yields
$\int\ell(|x|^2)Q_\omega v\,dx=0$. Consequently
$\int Q_\omega^3v\,dx<0$, a contradiction with
\eqref{eq:core-positive-cubic-moment}.
\end{enumerate}
Since all possibilities have been excluded, we obtain \eqref{eq:core-nonzero-slope}.
\end{proof}

\begin{lemma}
\label{lem:core-frequency-order}
Let $0<m<m_q$, and choose any positive constrained minimizer $Q_m$ and its
multiplier $\omega_m$. Then for every $0<n<m_q$,
\begin{equation}
 d_n\le d_m-\omega_m(n-m)
       -\frac{\int Q_m^4\,dx}{2m^2}(n-m)^2.
 \label{eq:core-energy-support}
\end{equation}
In particular, if $0<m_1<m_2<m_q$, every pair of positive constrained
minimizers $Q_1,Q_2$ at these masses, with corresponding multipliers
$\omega_1,\omega_2$, satisfies
\begin{equation}
 \omega_2-\omega_1\ge(m_2-m_1)
 \left(\frac{\int Q_1^4\,dx}{2m_1^2}
       +\frac{\int Q_2^4\,dx}{2m_2^2}\right)>0.
 \label{eq:core-frequency-order}
\end{equation}
\end{lemma}

\begin{proof}
From the Nehari identity and $E(Q_m)=d_m$, we have
\begin{equation}
 d_m+\omega_m m=\frac12\int Q_m^4\,dx.
 \label{eq:core-minimizer-action}
\end{equation}
Since
\[
M\left(\sqrt{\frac{n}{m}}Q_m\right)=\frac{n}{m}M(Q_m)=n,
\]
we have
\[
d_n\leq E\left(\sqrt{\frac{n}{m}}Q_m\right)=\frac{n}{m}\int\left(|\nabla Q_m|^2+|x|^2Q_m^2\right)dx-\frac{n^2}{2m^2}\int Q_m^4\,dx.
\]
Combining this with
\[
\int\left(|\nabla Q_m|^2+|x|^2Q_m^2\right)dx=d_m+\frac{1}{2}\int Q_m^4,
\]
we obtain
\begin{align*}
 d_n
 &\le \frac nm d_m
       -\frac12\left(\frac{n^2}{m^2}-\frac nm\right)\int Q_m^4\,dx.
\end{align*}
Set \(\delta=n-m\). Then
\[
\frac{n}{m}=1+\frac{\delta}{m},\qquad
\left(\frac{n}{m}\right)^2-\frac{n}{m}=\frac{\delta}{m}+\frac{\delta^2}{m^2}.
\]
By substituting, we have
\[
d_n\leq d_m+\left(\frac{d_m}{m}-\frac{\int Q_m^4}{2m}\right)\delta-\frac{\int Q_m^4}{2m^2}\delta^2.
\]
From \eqref{eq:core-minimizer-action}, it follows that the coefficient is
$d_m/m-\int Q_m^4\,dx/(2m)=-\omega_m$ for the linear term, which proves
\eqref{eq:core-energy-support}.
\par Let $\delta=m_2-m_1>0$. Applying \eqref{eq:core-energy-support} first with \((m,n)=(m_1,m_2)\), and then with \((m,n)=(m_2,m_1)\), we obtain
\[
 d_{m_2}\le d_{m_1}-\omega_1\delta
                    -\frac{\int Q_1^4\,dx}{2m_1^2}\delta^2,
\]
\[
 d_{m_1}\le d_{m_2}+\omega_2\delta
                    -\frac{\int Q_2^4\,dx}{2m_2^2}\delta^2.
\]
By adding the two inequalities and dividing by \(\delta\), we can prove \eqref{eq:core-frequency-order}. From the positivity
of both fourth power integrals, we can obtain the strictness.
\end{proof}

\begin{lemma}
\label{lem:core-endpoints}
The constrained energy levels satisfy
\begin{equation}
 d_m\ge2m\sqrt{1-m/m_q}>0,\qquad
 \lim_{m\downarrow0}\frac{d_m}{m}=2,\qquad
 \lim_{m\uparrow m_q}d_m=0.
 \label{eq:core-energy-endpoints}
\end{equation}
For any chosen positive minimizer and its associated multiplier,
\begin{equation}
 \lim_{m\downarrow0}\omega_m=-2,\qquad
 \lim_{m\uparrow m_q}\omega_m=+\infty.
 \label{eq:core-multiplier-endpoints}
\end{equation}
\end{lemma}

\begin{proof}
For $M(u)=m<m_q$, from the sharp Gagliardo--Nirenberg inequality \eqref{eq:sharp-gn}, we have
\[
 \int|u|^4\,dx\le\frac{2m}{m_q}\int|\nabla u|^2\,dx,
 \qquad
 E(u)\ge(1-m/m_q)\int|\nabla u|^2\,dx
                         +\int|x|^2|u|^2\,dx.
\]
By the arithmetic--geometric mean inequality and the
uncertainty inequality \eqref{eq:uncertainty}, we have
\begin{align*}
 E(u)
 &\ge2\sqrt{1-m/m_q}
       \left(\int|\nabla u|^2\,dx\right)^{1/2}
       \left(\int|x|^2|u|^2\,dx\right)^{1/2}\\
 &\ge2m\sqrt{1-m/m_q}.
\end{align*}
Taking the infimum, we can obtain the lower bound in
\eqref{eq:core-energy-endpoints}.
\par For the normalized Gaussian $g(x)=\pi^{-1/2}e^{-|x|^2/2}$, from the polar integration, we have
\[
 M(g)=1,\qquad\int|\nabla g|^2\,dx=1,
 \qquad\int|x|^2g^2\,dx=1,
 \qquad\int g^4\,dx=\frac1{2\pi}.
\]
Therefore
\[
 d_m\le E(\sqrt m\,g)=2m-\frac{m^2}{4\pi}.
\]
Dividing this estimate and the preceding lower bound by $m$ proves
$d_m/m\to2$ as $m\downarrow0$.

Let $q$ be the positive radial solution of $-\Delta q+q-q^3=0$ and
$m_q=M(q)$. Its exponential decay yields $q\in H$. Testing
\eqref{eq:q} with $q$ and $x\cdot\nabla q$, we have
\[
 \int|\nabla q|^2\,dx+m_q=\int q^4\,dx,\qquad
 m_q=\tfrac12\int q^4\,dx.
\]
Indeed, in the second test the gradient term is
$\int(|\nabla q|^2+\tfrac12 x\cdot\nabla |\nabla q|^2)\,dx=0$
in dimension two. The remaining terms follow by integrating
$x\cdot\nabla(q^2/2-q^4/4)$. By the exponential
decay of $q$ and $\nabla q$, the boundary terms vanish. Hence
\[
 \int q^4\,dx=2\int|\nabla q|^2\,dx {}=2m_q.
\]
For $u(x)=\sqrt{m/m_q}\,\lambda q(\lambda x)$ we have $M(u)=m$. Changing variables term by term, we have
\[
 E(u)=\frac m{m_q}(1-m/m_q)\lambda^2\int|\nabla q|^2\,dx
       +\frac m{m_q}\lambda^{-2}\int|x|^2q^2\,dx.
\]
Choosing
\[
 \lambda^4=\frac{\int|x|^2q^2\,dx}
                  {(1-m/m_q)\int|\nabla q|^2\,dx}
\]
makes the two terms equal. Consequently,
\[
 0<d_m\le2\frac m{m_q}
 \sqrt{(1-m/m_q)
              \left(\int|\nabla q|^2\,dx\right)
              \left(\int|x|^2q^2\,dx\right)}.
\]
When $m\uparrow m_q$, the right side tends to zero. This proves the last energy
limit in \eqref{eq:core-energy-endpoints}.
\par For the first multiplier limit, take $n=2m<m_q$ in
\eqref{eq:core-energy-support} and discard the nonpositive quadratic term:
\[
 \omega_m\le-\frac{d_{2m}-d_m}{m}.
\]
Since
\[
 \frac{d_{2m}-d_m}{m}=2\frac{d_{2m}}{2m}-\frac{d_m}{m}\longrightarrow2
\]
and each chosen minimizer satisfies $\omega_m>-2$ by
\eqref{eq:core-frequency-necessary}, it follows that
$\omega_m\to-2$ as $m\downarrow0$.
\par For the other endpoint, fix $0<n<m<m_q$. By the same support inequality, we have
\[
 d_n\le d_m+\omega_m(m-n),\qquad
 \omega_m\ge\frac{d_n-d_m}{m-n}.
\]
Along any sequence $m_j\uparrow m_q$, by
the already proved energy limit, we have
\[
 \liminf_{j\to\infty}\omega_{m_j}
   \ge\frac{d_n}{m_q-n}
   \ge\frac{2n}{\sqrt{m_q}\sqrt{m_q-n}},
\]
which holds for every fixed $n<m_q$, and tends to $+\infty$ as
$n\uparrow m_q$. Hence, when $m\uparrow m_q$, $\omega_m\to+\infty$.
\end{proof}

\subsection{Completion of the global monotonicity argument}

\begin{proof}[Proof of Theorem~\ref{thm:main}]
Retain the mass function
\[
 f(\omega)=M(Q_\omega)=\int Q_\omega^2\,dx,
 \qquad -2<\omega<\infty.
\]
By Lemma~\ref{lem:core-branch}, we have $f\in C^1((-2,\infty))$ and
\[
 f'(\omega)=2\int Q_\omega\partial_\omega Q_\omega\,dx.
\]
By Lemma~\ref{lem:core-nonzero-slope}, the continuous derivative $f'$ is nowhere zero. Since $(-2,\infty)$ is connected, and the derivative satisfies the intermediate value property, it follows that \(f'\) retains the same sign throughout the interval.
\par Choose
$0<m_1<m_2<m_q$ and any positive constrained minimizers $Q_1,Q_2$ with
multipliers $\omega_1,\omega_2$. By fixed-frequency uniqueness, we have
$Q_j=Q_{\omega_j}$, so
\[
 f(\omega_1)=m_1<m_2=f(\omega_2).
\]
From Lemma~\ref{lem:core-frequency-order}, we can obtain $\omega_1<\omega_2$.
By the mean value theorem, there exists $\xi\in(\omega_1,\omega_2)$ such that
\[
 f'(\xi)=\frac{m_2-m_1}{\omega_2-\omega_1}>0.
\]
So we have
\begin{equation}
 f'(\omega)>0\qquad\text{for every }\omega>-2.
 \label{eq:core-global-positive-slope}
\end{equation}
Since $f$ is strictly increasing,
its limits at both endpoints exist in the extended real line. Choose any
$m_j\downarrow0$ and corresponding positive constrained minimizers.
By uniqueness at fixed frequency and Lemma~\ref{lem:core-endpoints}, we have
\[
 f(\omega_{m_j})=m_j\longrightarrow0,\qquad
 \omega_{m_j}\longrightarrow-2.
\]
Thus the lower endpoint limit of the monotone function $f$ is zero.
Similarly, for any $m_j\uparrow m_q$, we have
\[
 f(\omega_{m_j})=m_j\longrightarrow m_q,\qquad
 \omega_{m_j}\longrightarrow+\infty,
\]
so its upper endpoint limit is $m_q$. Consequently,
\begin{equation}
 \lim_{\omega\downarrow-2}M(Q_\omega)=0,
 \qquad \lim_{\omega\to\infty}M(Q_\omega)=m_q.
 \label{eq:core-mass-endpoints}
\end{equation}
Combining these limits with continuity and \eqref{eq:core-global-positive-slope}, we conclude that
\begin{equation}
 f:(-2,\infty)\longrightarrow(0,m_q)
 \quad\text{is a strictly increasing }C^1\text{ bijection}.
 \label{eq:core-mass-bijection}
\end{equation}
Finally, since $f'(\omega)>0$, it follows that the one-dimensional inverse function theorem applies at each
frequency. The local \(C^1\) inverses agree on overlaps by injectivity and patch together into a global \(C^1\) inverse. Hence \(f\) is a \(C^1\) diffeomorphism.
\end{proof}

\begin{proof}[Proof of Theorem~\ref{thm:normalized}]
For each $0<m<m_q$, by Proposition~\ref{prop:mass-existence}, we have the
existence of a positive constrained minimizer. Suppose that $Q_1,Q_2$ are two such minimizers at the same mass $m$, with
multipliers $\omega_1,\omega_2$. By uniqueness at fixed frequency, we have
$Q_j=Q_{\omega_j}$. Hence
\[
 f(\omega_1)=M(Q_1)=m=M(Q_2)=f(\omega_2).
\]
From the injectivity in \eqref{eq:core-mass-bijection}, we can obtain
$\omega_1=\omega_2$. By uniqueness at fixed frequency, we have
$Q_1=Q_2$. Thus \(Q_m\) and \(\omega_m\) are single-valued functions of the mass.
More generally, if $Q>0$ solves \eqref{eq:stationary} with $M(Q)=m$,
then Proposition~\ref{prop:fixed-frequency} gives $\omega>-2$ and
$Q=Q_\omega$. Hence $f(\omega)=m=f(\omega_m)$, so $\omega=\omega_m$
and $Q=Q_m$. This proves uniqueness among all positive normalized solutions.
\par Let $u\in S_m$. By the diamagnetic
inequality, we have $E(|u|)\le E(u)=d_m$, and $M(|u|)=m$. Hence $|u|$ is
also a constrained minimizer, and equality holds in the gradient inequality.
By the argument of Proposition~\ref{prop:mass-existence}, $|u|$ is smooth
and strictly positive. Hence $|u|=Q_m$.
Since $Q_m$ is smooth and positive, $w=u/Q_m\in H^1_{\mathrm{loc}}$
and $|w|=1$ almost everywhere. By $\operatorname{Re}(\overline w\nabla w)=0$, we have
\[
 |\nabla u|^2=|\nabla Q_m|^2+Q_m^2|\nabla w|^2
 \quad\text{almost everywhere},
\]
and $\int Q_m^2|\nabla w|^2\,dx=0$. By $Q_m>0$, we have $\nabla w=0$ almost
everywhere, and by the connectedness of $\mathbb{R}^2$, we have
$w=e^{i\theta}$ for a constant $\theta\in\mathbb{R}$. Conversely, constant
phase multiplication preserves both mass and energy. Thus
\[
 S_m=\{e^{i\theta}Q_m:\theta\in\mathbb{R}\}.
\]
\par
For any $\omega>-2$, set $m=M(Q_\omega)$. Theorem~\ref{thm:main} ensures
$0<m<m_q$. Choose a positive constrained minimizer $Q_m$ with multiplier
$\omega_m$. Since $Q_m=Q_{\omega_m}$,
\[
 f(\omega_m)=m=f(\omega).
\]
Injectivity yields $\omega_m=\omega$, so uniqueness at fixed frequency yields
\begin{equation}
 Q_\omega=Q_m,\qquad E(Q_\omega)=d_{M(Q_\omega)}.
 \label{eq:core-all-positive-minimize}
\end{equation}
Recall the definitions
\[
 \omega_q=\sup\{\omega>-2:M(Q_\omega)<m_q\},
 \qquad
 \mu=\{\omega_m:0<m<m_q\}.
\]
By \eqref{eq:core-mass-bijection}, we have $M(Q_\omega)<m_q$ for all $\omega>-2$. By \eqref{eq:core-all-positive-minimize}, every $\omega>-2$ occurs
as a constrained minimizer multiplier. Then
\begin{equation}
 \omega_q=+\infty,\qquad \mu=(-2,\infty).
 \label{eq:core-frequency-range}
\end{equation}
The reverse inclusion follows from \eqref{eq:core-frequency-necessary}. By the same mass identity, we have \(\omega_m=f^{-1}(m)\). By differentiating this inverse relation, we have
\begin{equation}
 \frac{d\omega_m}{dm}=\frac{1}{f'(\omega_m)}>0.
 \label{eq:core-inverse-derivative}
\end{equation}
\end{proof}

\begin{proof}[Proof of Corollary~\ref{cor:energy}]
By $Q_m=Q_{\omega_m}$, \eqref{eq:core-inverse-derivative} and Lemma~\ref{lem:core-branch}, \(m\mapsto Q_m\) is an \(H\)-valued \(C^1\) curve. The weak Euler--Lagrange equation and the mass constraint are
\[
 E'(Q_m)=-\omega_m M'(Q_m),\qquad M(Q_m)=m.
\]
By differentiating $d_m=E(Q_m)$ and then differentiating the mass constraint,
we obtain
\begin{align}
 \frac{d d_m}{dm}
 &=E'(Q_m)[\partial_mQ_m]
   =-\omega_m M'(Q_m)[\partial_mQ_m]
   =-\omega_m,\label{eq:core-energy-first-derivative}
 \end{align}
 \begin{align}
 \frac{d^2 d_m}{dm^2}
 &=-\frac{d\omega_m}{dm}
   =-\frac{1}{f'(\omega_m)}<0.
 \label{eq:core-energy-second-derivative}
\end{align}
Thus $d_m$ is a strictly concave $C^2$ function on $(0,m_q)$, and by Lemma~\ref{lem:core-endpoints}, we can prove the asserted energy endpoint limits.
\end{proof}

\section{Orbital stability as a consequence of uniqueness}
\label{sec:orbital-stability}
In this section, we use the constrained minimization argument of Cazenave--Lions~\cite{cazenavelions}; its applicability to subthreshold masses for the critical GP equation was established by Zhang~\cite{zhang00}. Theorem~\ref{thm:normalized} identifies this stable set of minimizers with a single phase orbit.

\begin{lemma}\label{lemma:minimizing-compactness}
Let $0<m<m_q$. If $M(u_n)=m$ and $E(u_n)\to d_m$, then a subsequence
converges strongly in $H$ to an element of $S_m$.
\end{lemma}
\begin{proof}
By coercivity~\eqref{eq:coercivity}, $(u_n)$ is bounded in $H$. By
Lemma~\ref{lemma:compact-embedding}, after taking a subsequence, we have
\[
 u_n\rightharpoonup u\quad\hbox{in }H,
 \qquad u_n\longrightarrow u\quad\hbox{in }L^2\cap L^4.
\]
The limit has mass $m$. By the weak lower semicontinuity of the quadratic
terms and strong $L^4$ convergence, we have $d_m\le E(u)\le\liminf_n E(u_n)=d_m$,
so $u\in S_m$. Moreover,
\begin{align*}
 \int\bigl(|\nabla u_n|^2+|x|^2|u_n|^2\bigr)\,dx
 &=E(u_n)+\frac12\int|u_n|^4\,dx\\
 &\longrightarrow E(u)+\frac12\int|u|^4\,dx
  =\int\bigl(|\nabla u|^2+|x|^2|u|^2\bigr)\,dx.
\end{align*}
Combined with $L^2$ convergence, we have $\|u_n\|_H\to\|u\|_H$. Weak convergence in $H$ now implies strong convergence and proves
Lemma~\ref{lemma:minimizing-compactness}.
\end{proof}

For $0<m<m_q$, set $\mathcal O_m=\{e^{i\theta}Q_m:\theta\in\mathbb R\}$.
By Theorem~\ref{thm:normalized}, we have
\begin{equation}\label{eq:minimizer-orbit}
 S_m=\mathcal O_m.
\end{equation}
\begin{proof}[Proof of Theorem~\ref{thm:stability}]
Fix $0<m<m_q$.
For every $\varphi_0\in H$,
\[
 \big|\|\varphi_0\|_2-\sqrt m\big|
 \le\operatorname{dist}_H(\varphi_0,\mathcal O_m).
\]
Thus, whenever the distance is less than
$\min\{\sqrt m,\sqrt{m_q}-\sqrt m\}$, the mass lies in $(0,m_q)$ and
the solution is global by Section~\ref{sec:preliminaries}. %
Suppose that $\mathcal O_m$ is not orbitally stable in $H$.
Then there exist $\varepsilon_0>0$ and initial data $\varphi_{0,n}$ in this
neighborhood approaching $\mathcal O_m$ for which
$\sup_{t\ge0}\operatorname{dist}_H(\varphi_n(t),\mathcal O_m)\ge2\varepsilon_0$.
Therefore, we can choose times $t_n\ge0$ such that
\begin{equation}\label{eq:stability-contradiction}
 \operatorname{dist}_H(\varphi_{0,n},\mathcal O_m)\longrightarrow0,
 \qquad
 \operatorname{dist}_H(\varphi_n(t_n),\mathcal O_m)\ge\varepsilon_0,
\end{equation}
where $\varphi_n$ is the solution with initial value $\varphi_{0,n}$.
By the continuity of $M$ and $E$ in $H$, and their invariance under constant phase,
we can obtain
\[
 m_n:=M(\varphi_{0,n})\longrightarrow m,
 \qquad E(\varphi_{0,n})\longrightarrow d_m.
\]
Set $v_n=\varphi_n(t_n)$. By the conservation of mass and energy, we have
\[
 M(v_n)=m_n,\qquad E(v_n)=E(\varphi_{0,n})\longrightarrow d_m.
\]
Since $1-m_n/m_q$ is bounded below by a fixed positive constant,
\eqref{eq:coercivity} gives a uniform bound on $\|v_n\|_H$. The masses $m_n$ need not equal $m$. Define
\[
 c_n=\sqrt{m/m_n}\longrightarrow1,\qquad w_n=c_nv_n.
\]
Then $M(w_n)=m$ and $\|w_n-v_n\|_H\to0$. More explicitly,
\[
 E(w_n)-E(v_n)
 =(c_n^2-1)\int\bigl(|\nabla v_n|^2+|x|^2|v_n|^2\bigr)\,dx
  -\frac12(c_n^4-1)\int|v_n|^4\,dx\longrightarrow0,
\]
since both integrals are uniformly bounded. Thus $E(w_n)\to d_m$.
\par \((w_n)\) is a minimizing sequence of mass exactly \(m\). By Lemma~\ref{lemma:minimizing-compactness}, after passing to a subsequence, we have \(w_n\to w\) strongly in \(H\), with \(w\in S_m=\mathcal O_m\). Therefore,
\[
 \operatorname{dist}_H(v_n,\mathcal O_m)
 \le\|v_n-w_n\|_H+\|w_n-w\|_H\longrightarrow0,
\]
which contradicts
\[
\operatorname{dist}_H(\varphi_n(t_n),\mathcal O_m)\geq\varepsilon_0
\]
in~\eqref{eq:stability-contradiction}.
\par Finally, by Theorems~\ref{thm:main} and~\ref{thm:normalized}, it follows that each $Q_\omega$, with \(\omega>-2\), is the unique positive minimizer
at mass \(M(Q_{\omega})\in(0,m_q)\).
The phase orbit of the standing wave $e^{i\omega t}Q_\omega$ is the same
orbit as that of $Q_\omega$. This proves orbital stability over the frequency interval.
\end{proof}

\section{The quartic family at arbitrary positive strength}
\label{sec:quartic-extension}

\subsection{Variational and fixed-frequency structure}
\label{subsec:quartic-preliminaries}

In this section, we fix $\varepsilon>0$ and set
\begin{equation}
V_\varepsilon(x)=|x|^2+\varepsilon|x|^4, \qquad
H_\varepsilon=\left\{u\in H^1(\mathbb R^2;\mathbb C):
              \int V_\varepsilon(x)|u|^2\,dx<\infty\right\},
\label{eq:quartic-space}
\end{equation}
\begin{equation}
\begin{aligned}
A_\varepsilon(u)&=\int\bigl(|\nabla u|^2+V_\varepsilon|u|^2\bigr)\,dx, &
\|u\|_{H_\varepsilon}^2&=A_\varepsilon(u)+M(u), \\
C(u)&=\int|u|^4\,dx, &
E_\varepsilon(u)&=A_\varepsilon(u)-\frac12C(u).
\end{aligned}
\label{eq:quartic-energy}
\end{equation}
The mass $M$ is defined in \eqref{eq:energy}, and the free critical mass $m_q=M(q)$ is defined in \eqref{eq:q}. When taking variational derivatives, we use the real Hilbert space structure on the complex
space $H_\varepsilon$.
Let $H_{\varepsilon,\mathbb R}$ for its subspace of real-valued functions
and $H_{\varepsilon,\mathrm{rad},\mathbb R}$ for the real radial subspace.
Define
\begin{align}
 \lambda_0(\varepsilon)
   &=\inf\{A_\varepsilon(u):u\in H_\varepsilon,\ M(u)=1\}.
      \label{eq:quartic-linear-eigenvalue}
\end{align}
We also define the following functionals and the Nehari manifold.
\begin{equation}
\begin{gathered}
A_{\omega,\varepsilon}(u) = A_\varepsilon(u) + \omega M(u), \qquad
S_{\omega,\varepsilon}(u) = E_\varepsilon(u) + \omega M(u), \\
N_{\omega,\varepsilon}(u) = A_{\omega,\varepsilon}(u) - C(u), \qquad
P_\varepsilon(u) = \int \left( |\nabla u|^2 - |x|^2|u|^2 - 2\varepsilon|x|^4|u|^2 - \frac{1}{2}|u|^4 \right) dx, \\
\mathcal{N}_{\omega,\varepsilon} = \{u \in H_\varepsilon \setminus \{0\} : N_{\omega,\varepsilon}(u) = 0\}.
\end{gathered}
\label{eq:quartic-functionals}
\end{equation}

For $0<m<m_q$, let
\begin{equation}
 d_{m,\varepsilon}=\inf\{E_\varepsilon(u):u\in H_\varepsilon,
                                      \ M(u)=m\},\qquad
 S_{m,\varepsilon}=\{u\in H_\varepsilon:M(u)=m,
                                \ E_\varepsilon(u)=d_{m,\varepsilon}\}.
 \label{eq:quartic-mass-problem}
\end{equation}
Here $S_{m,\varepsilon}$ denotes the set of energy minimizers at
mass $m$, but $S_{\omega,\varepsilon}(u)$ is the action of $u$ at
frequency $\omega$.

\begin{lemma}\label{lem:quartic-form-compactness}
For each $2\le p<\infty$,
the embedding $H_\varepsilon\hookrightarrow L^p(\mathbb R^2)$ is compact.
Moreover,
\(\lambda_0(\varepsilon)>2\). This infimum is attained by a real positive
radial function \(g_\varepsilon\) with \(M(g_\varepsilon)=1\). The function
\(g_\varepsilon\) satisfies
\begin{equation}
 (-\Delta+V_\varepsilon)g_\varepsilon
       =\lambda_0(\varepsilon)g_\varepsilon.
 \label{eq:quartic-linear-state}
\end{equation}
For each $\omega>-\lambda_0(\varepsilon)$, the quadratic form
$A_{\omega,\varepsilon}$ is equivalent to $\|\cdot\|_{H_\varepsilon}^2$.
More precisely,
\begin{equation}
 \frac{\lambda_0(\varepsilon)}{1+\lambda_0(\varepsilon)}
 \min\left\{1,1+\frac\omega{\lambda_0(\varepsilon)}\right\}
 \|u\|_{H_\varepsilon}^2
 \le A_{\omega,\varepsilon}(u)
 \le(1+|\omega|)\|u\|_{H_\varepsilon}^2.
 \label{eq:quartic-form-coercivity}
\end{equation}
If a positive solution of \eqref{eq:quartic-stationary} in \(H_{\varepsilon}\) exists, then \(\omega>-\lambda_0(\varepsilon)\).
\end{lemma}

\begin{proof}
Since
\[
 \int_{|x|>R}|u|^2\,dx
 \le\frac1{\varepsilon R^4}
           \int\varepsilon|x|^4|u|^2\,dx,
\]
an $H_\varepsilon$-bounded sequence has uniformly small $L^2$ tails.
By local Rellich compactness, we have the global $L^2$ compactness.

For $2<p<\infty$, choose $p<r<\infty$. From interpolation between strong
$L^2$ convergence and boundedness in $L^r$ from the two-dimensional
Sobolev embedding, we can obtain the strong $L^p$ convergence.
\par A minimizing sequence $(u_n)$ for \eqref{eq:quartic-linear-eigenvalue}
is bounded in $H_\varepsilon$ since $M(u_n)=1$ and
$A_\varepsilon(u_n)\to\lambda_0(\varepsilon)<\infty$,
where finiteness follows by testing with a smooth compactly supported
function of unit mass.
A subsequence converges weakly in $H_\varepsilon$ and strongly in $L^2$,
so its limit still has mass one. Weak lower semicontinuity of
$A_\varepsilon$ yields a minimizer. Taking its modulus and then its
Schwarz rearrangement preserves the mass and cannot increase either
quadratic term, since $V_\varepsilon$ is radially increasing.
This yields a nonnegative radial minimizer $g_\varepsilon$.
Applying the Lagrange multiplier rule to minimization on the real unit sphere in \(L^{2}\), we obtain the weak equation
$(-\Delta+V_\varepsilon)g_\varepsilon=\lambda g_\varepsilon$.
Testing with $g_\varepsilon$ yields
$\lambda=A_\varepsilon(g_\varepsilon)=\lambda_0(\varepsilon)$,
which proves \eqref{eq:quartic-linear-state}.%
By local elliptic regularity and the strong
maximum principle, $g_\varepsilon$ is smooth and strictly positive.
\par Suppose that $u\in C_c^\infty(\mathbb R^2;\mathbb C)$.
Expanding the square, we have
\[
\int|\nabla u+xu|^2\,dx
=\int\bigl(|\nabla u|^2+|x|^2|u|^2\bigr)\,dx
+2\operatorname{Re}\int x\cdot(\bar u\,\nabla u)\,dx .
\]
Since $2\operatorname{Re}(\bar u\,\nabla u)=\nabla|u|^2$, the last term is
\[
\int x\cdot\nabla|u|^2\,dx=-\int(\nabla\cdot x)\,|u|^2\,dx=-2M(u),
\]
where the integration by parts produces no boundary term because $u$ is
compactly supported, and $\nabla\cdot x=2$ in two dimensions.
Nonnegativity of the square yields the harmonic-oscillator inequality
\[
 \int\bigl(|\nabla u|^2+|x|^2|u|^2\bigr)\,dx\ge2M(u).
\]
\par For a general $u\in H$, choose $u_n\in C_c^\infty(\mathbb R^2;\mathbb C)$
with $u_n\to u$ in $H$; such a sequence exists because $C_c^\infty$ is
dense in $H$ by truncation and mollification. Then
$\int|\nabla u_n|^2dx\to\int|\nabla u|^2dx$,
$\int|x|^2|u_n|^2dx\to\int|x|^2|u|^2dx$, and $M(u_n)\to M(u)$, so the
inequality passes to the limit in $H$.
\par Consequently,
\[
 \lambda_0(\varepsilon)
 =A_\varepsilon(g_\varepsilon)
 \ge2+\varepsilon\int|x|^4g_\varepsilon^2\,dx>2.
\]
By definition, we have $A_\varepsilon(u)\ge\lambda_0(\varepsilon)M(u)$.
If $\omega\ge0$, then $A_{\omega,\varepsilon}\ge A_\varepsilon$.
If $-\lambda_0(\varepsilon)<\omega<0$, we have
\[
 A_{\omega,\varepsilon}(u)
 \ge\left(1+\frac\omega{\lambda_0(\varepsilon)}\right)A_\varepsilon(u).
\]
Combining this with
$\|u\|_{H_\varepsilon}^2\le(1+\lambda_0(\varepsilon)^{-1})
A_\varepsilon(u)$, we obtain the lower bound in
\eqref{eq:quartic-form-coercivity}.
From $A_{\omega,\varepsilon}(u)
\le A_\varepsilon(u)+|\omega|M(u)$, we have the upper bound.
\par Finally, testing \eqref{eq:quartic-stationary} with
$g_\varepsilon$ and \eqref{eq:quartic-linear-state} with $Q$,
then subtracting, we have
\[
 (\omega+\lambda_0(\varepsilon))\int Qg_\varepsilon\,dx
          =\int Q^3g_\varepsilon\,dx>0.
\]
By the form-space bounds and the $L^4$
embedding, all pairings are finite. Since $\int Qg_\varepsilon\,dx > 0$,
we conclude that $\omega>-\lambda_0(\varepsilon)$.
\end{proof}

\begin{proposition}\label{prop:quartic-mass-existence}
For each $0<m<m_q$, the set $S_{m,\varepsilon}$ is nonempty.
Every element of $S_{m,\varepsilon}$ is a constant phase multiple of a
smooth positive minimizer $Q_{m,\varepsilon}$. Each positive
minimizer is radial about the origin and strictly decreasing in $r>0$.
The multiplier satisfies
$\omega_{m,\varepsilon}>-\lambda_0(\varepsilon)$, and
\begin{equation}
 M(Q_{m,\varepsilon})=m,\quad
 E_\varepsilon(Q_{m,\varepsilon})=d_{m,\varepsilon},\quad
 N_{\omega_{m,\varepsilon},\varepsilon}(Q_{m,\varepsilon})
     =P_\varepsilon(Q_{m,\varepsilon})=0.
 \label{eq:quartic-mass-identities}
\end{equation}
Neither the positive minimizer nor its multiplier is assumed unique
in this proposition or in the ordering and endpoint arguments below.
\end{proposition}

\begin{proof}
By the sharp Gagliardo--Nirenberg inequality~\eqref{eq:sharp-gn}, we have
\begin{equation}
 E_\varepsilon(u)\ge
 \left(1-\frac{M(u)}{m_q}\right)\int|\nabla u|^2\,dx
       +\int V_\varepsilon|u|^2\,dx.
 \label{eq:quartic-mass-coercivity}
\end{equation}
Let $(u_n)\subset H_\varepsilon$ be a minimizing sequence. Then
$M(u_n)=m$ and $E_\varepsilon(u_n)\to d_{m,\varepsilon}$.
By \eqref{eq:quartic-mass-coercivity}, for all $n$ large enough, we have
\begin{equation}\label{eq:min-seq-bound}
\int|\nabla u_n|^2\,dx\le\Bigl(1-\frac{m}{m_q}\Bigr)^{-1}
\bigl(d_{m,\varepsilon}+1\bigr),
\qquad
\int V_\varepsilon|u_n|^2\,dx\le d_{m,\varepsilon}+1.
\end{equation}
Since $M(u_n)=m$, we obtain $\sup_n\|u_n\|_{H_\varepsilon}<\infty$.
Up to a subsequence, from Lemma~\ref{lem:quartic-form-compactness}, we have
\[
u_n\rightharpoonup u\ \text{in }H_\varepsilon,
\qquad
u_n\to u\ \text{in }L^2(\mathbb R^2)\cap L^4(\mathbb R^2).
\]
Hence $M(u)=m$ and $\int|u_n|^4dx\to\int|u|^4dx$.
By weak lower semicontinuity of the quadratic part, we have
\[
A_\varepsilon(u)\le\liminf_{n\to\infty}A_\varepsilon(u_n).
\]
It follows that
\[
E_\varepsilon(u)\le\liminf_{n\to\infty}E_\varepsilon(u_n)
=d_{m,\varepsilon}.
\]
As $M(u)=m$, from the definition of
$d_{m,\varepsilon}$, we can obtain the reverse inequality. Thus $E_\varepsilon(u)=d_{m,\varepsilon}$. By the diamagnetic inequality
$|\nabla|u||\le|\nabla u|$ a.e., we have
\[
M(|u|)=m,\qquad E_\varepsilon(|u|)\le E_\varepsilon(u)=d_{m,\varepsilon}.
\]
Therefore, $|u|$ is also a minimizer.
The real derivative
$M'(|u|)[h]=2\operatorname{Re}\int |u|\bar h\,dx$
satisfies $M'(|u|)[|u|]=2m>0$. Hence the Lagrange multiplier theorem yields
a real number $\omega_{m,\varepsilon}$ such that
$E_\varepsilon'(|u|)+\omega_{m,\varepsilon}M'(|u|)=0$.
Testing in real directions yields the weak equation in
\eqref{eq:quartic-stationary} with $\omega=\omega_{m,\varepsilon}$.
By local elliptic regularity and the strong maximum principle, we have
$|u|\in C^2(\mathbb R^2)$ and $|u|>0$.
From the elliptic bootstrapping, we can obtain $|u|\in C^\infty(\mathbb R^2)$.
By Lemma~\ref{lem:quartic-form-compactness}, we have
$\omega_{m,\varepsilon}>-\lambda_0(\varepsilon)$.
Finally, by testing \eqref{eq:quartic-stationary} with $|u|$, we have
\begin{equation}\label{eq:nehari-id}
A_\varepsilon(|u|)+\omega_{m,\varepsilon}\,m=\int|u|^4\,dx.
\end{equation}
This is the Nehari identity in \eqref{eq:quartic-mass-identities}.
Let $Q$ be any positive minimizer, with its own multiplier
denoted by $\omega_{m,\varepsilon}$, and let $Q^*$ be its Schwarz
rearrangement. Schwarz rearrangement preserves every $L^p$ norm.
The P\'olya--Szeg\"o inequality controls its Dirichlet integral. Hence
\begin{equation}\label{eq:rearr-basic}
M(Q^*)=M(Q)=m,\qquad
\int (Q^*)^4\,dx=\int Q^4\,dx,\qquad
\int|\nabla Q^*|^2\,dx\le\int|\nabla Q|^2\,dx .
\end{equation}
Since $r\mapsto V_\varepsilon(r)$ is nondecreasing, the potential term
also does not increase. Thus
\begin{equation}\label{eq:rearr-pot}
\int V_\varepsilon\,(Q^*)^2\,dx\le\int V_\varepsilon\,Q^2\,dx .
\end{equation}
From \eqref{eq:rearr-basic} and \eqref{eq:rearr-pot}, we obtain
$E_\varepsilon(Q^*)\le E_\varepsilon(Q)=d_{m,\varepsilon}$ and
$M(Q^*)=m$. Hence $Q^*$ is also a minimizer. Therefore, equality holds in
\eqref{eq:rearr-pot}, namely
\begin{equation}\label{eq:rearr-eq}
\int V_\varepsilon\,Q^2\,dx=\int V_\varepsilon\,(Q^*)^2\,dx .
\end{equation}

For $t>0$, we set $E_t=\{x:Q(x)^2>t\}$. Since $Q^2\in L^1$, the set $E_t$
has finite measure for a.e.\ $t>0$. Let $R_t=(|E_t|/\pi)^{1/2}$. Then
$|B_{R_t}|=|E_t|$. Since $V_\varepsilon(r)$ is strictly increasing for
$r>0$, we have
\begin{equation}\label{eq:bathtub}
\int_{E_t}V_\varepsilon\,dx-\int_{B_{R_t}}V_\varepsilon\,dx
=\int_{E_t\setminus B_{R_t}}V_\varepsilon\,dx
-\int_{B_{R_t}\setminus E_t}V_\varepsilon\,dx
\ge V_\varepsilon(R_t)\,
\bigl(|E_t\setminus B_{R_t}|-|B_{R_t}\setminus E_t|\bigr)=0.
\end{equation}
If equality holds, then $|E_t\,\triangle\,B_{R_t}|=0$. Indeed,
$V_\varepsilon>V_\varepsilon(R_t)$ a.e.\ on the first difference set,
and $V_\varepsilon<V_\varepsilon(R_t)$ a.e.\ on the second difference set.

The superlevel sets of $(Q^*)^2$ are the balls $B_{R_t}$ up to null sets.
By the layer-cake representation, we have
\[
\int V_\varepsilon\,Q^2\,dx=\int_0^\infty\!\!\int_{E_t}V_\varepsilon\,dx\,dt,
\qquad
\int V_\varepsilon\,(Q^*)^2\,dx
=\int_0^\infty\!\!\int_{B_{R_t}}V_\varepsilon\,dx\,dt.
\]
Combining this with \eqref{eq:rearr-eq} and \eqref{eq:bathtub}, we obtain
$|E_t\,\triangle\,B_{R_t}|=0$ for a.e.\ $t>0$. We then apply the
layer-cake representation to $Q^2$ and $(Q^*)^2$. This gives
$Q^2=(Q^*)^2$ a.e., that is,
\begin{equation}\label{eq:rearr-conclusion}
Q=Q^*\quad\text{a.e.}
\end{equation}
Hence $Q$ is radial and nonincreasing.

Set $z=-Q'\ge0$. By differentiating the radial equation, we have
\[
 \left[-\frac{d^2}{dr^2}-\frac1r\frac d{dr}+\frac1{r^2}
          +V_\varepsilon(r)+\omega_{m,\varepsilon}-3Q^2\right]z
       =(2r+4\varepsilon r^3)Q>0\qquad(r>0).
\]
An interior zero of $z$ would be a local minimum, and the left-hand side
would be nonpositive at this point. Hence $Q'(r)<0$ for every $r>0$.

\par For a complex-valued minimizer $u$, we set $Q=|u|>0$ and write locally
$w=u/Q$. On compact sets, $Q$ is bounded away from zero, so
$w\in H^1_{\mathrm{loc}}$, $|w|=1$, and
$\operatorname{Re}(\bar w\nabla w)=\tfrac12\nabla|w|^2=0$.
Thus the product rule yields
\[
 |\nabla u|^2=|\nabla Q|^2+Q^2|\nabla w|^2
 \quad\text{almost everywhere}.
\]
By the equality of the energies of $u$ and $Q$, we have
$\int Q^2|\nabla w|^2\,dx=0$, so $\nabla w=0$ a.e.
By connectedness, we have $u=e^{i\theta}Q$.
\par Let $Q_\lambda(x)=\lambda Q(\lambda x)$,
so that $M(Q_\lambda)=m$. Changing variables term by term, we have
\begin{align}
 E_\varepsilon(Q_\lambda)
 &=\lambda^2\left(\int|\nabla Q|^2\,dx-\frac12\int Q^4\,dx\right)
   +\lambda^{-2}\int|x|^2Q^2\,dx
   +\varepsilon\lambda^{-4}\int|x|^4Q^2\,dx,\nonumber\\
 \frac d{d\lambda}E_\varepsilon(Q_\lambda)
 &=\frac2\lambda P_\varepsilon(Q_\lambda).
 \label{eq:quartic-dilation}
\end{align}
The scalar energy has a minimum at $\lambda=1$, so
$P_\varepsilon(Q)=0$.
Substituting $P_\varepsilon(Q)=0$ into the energy and using
\eqref{eq:nehari-id} for the action, we obtain
\begin{equation}
 d_{m,\varepsilon}
   =2\int|x|^2Q_{m,\varepsilon}^2\,dx
      +3\varepsilon\int|x|^4Q_{m,\varepsilon}^2\,dx,
 \qquad
 d_{m,\varepsilon}+\omega_{m,\varepsilon}m
      =\frac12 C(Q_{m,\varepsilon}).
 \label{eq:quartic-energy-identities}
\end{equation}
\end{proof}

\begin{lemma}
\label{lem:quartic-nehari}
For each $\omega>-\lambda_0(\varepsilon)$, equation
\eqref{eq:quartic-stationary} has a positive solution, which
minimizes $E_\varepsilon+\omega M$ on $\mathcal N_{\omega,\varepsilon}$.
At any positive Nehari minimizer $Q$, the quadratic form
\[
 \mathfrak q_{\omega,\varepsilon}(h)
 =\int\bigl(|\nabla h|^2+(V_\varepsilon+\omega-3Q^2)h^2\bigr)\,dx
\]
has negative index exactly one on the real space. If $Q$ is radial, the same conclusion also holds on the real radial subspace.
\end{lemma}

\begin{proof}
Set
\begin{equation}\label{eq:k-inf}
k_{\omega,\varepsilon}
:=\inf_{u\in H_\varepsilon\setminus\{0\}}
\frac{A_{\omega,\varepsilon}(u)}{\sqrt{C(u)}}
=\inf\bigl\{A_{\omega,\varepsilon}(u):\ u\in H_\varepsilon,\ C(u)=1\bigr\}.
\end{equation}
Indeed, for every nonzero $u\in H_\varepsilon$, homogeneity gives
\[
 C\left(\frac{u}{C(u)^{1/4}}\right)=1,\qquad
 A_{\omega,\varepsilon}\left(\frac{u}{C(u)^{1/4}}\right)
 =\frac{A_{\omega,\varepsilon}(u)}{\sqrt{C(u)}}.
\]
This normalization fixes each $u$ with $C(u)=1$.
Testing with a nonzero smooth function of compact support gives
$k_{\omega,\varepsilon}<\infty$. By coercivity,
$A_{\omega,\varepsilon}(u)\ge c_{\omega,\varepsilon}\|u\|_{H_\varepsilon}^2$.
From the continuous embedding $H_\varepsilon\hookrightarrow L^4$, we have
$C(u)\le c_4\|u\|_{H_\varepsilon}^4$. Hence, on the set $C(u)=1$, we have
\begin{equation}\label{eq:k-lower}
A_{\omega,\varepsilon}(u)
\ge c_{\omega,\varepsilon}\|u\|_{H_\varepsilon}^2
\ge c_{\omega,\varepsilon}\,c_4^{-1/2}>0.
\end{equation}
It follows that
$k_{\omega,\varepsilon}\ge c_{\omega,\varepsilon}\,c_4^{-1/2}>0$.
By the diamagnetic inequality,
\[
C(|u|)=C(u),\qquad A_{\omega,\varepsilon}(|u|)\le A_{\omega,\varepsilon}(u).
\]
Therefore, the infimum in \eqref{eq:k-inf} is unchanged when $u$ ranges over
complex, real, or nonnegative functions.

Let $C(u_n)=1$ and $A_{\omega,\varepsilon}(u_n)\to k_{\omega,\varepsilon}$.
By coercivity, $\sup_n\|u_n\|_{H_\varepsilon}<\infty$.
Up to a subsequence, we have
\[
u_n\rightharpoonup w\ \text{in }H_\varepsilon,
\qquad
u_n\to w\ \text{in }L^4(\mathbb R^2).
\]
Hence $C(w)=\lim_{n\to\infty} C(u_n)=1$. By weak lower semicontinuity of the positive
quadratic form,
\[
A_{\omega,\varepsilon}(w)\le\liminf_{n\to\infty}A_{\omega,\varepsilon}(u_n)
=k_{\omega,\varepsilon}.
\]
Thus $A_{\omega,\varepsilon}(w)=k_{\omega,\varepsilon}$, and the infimum is
attained. Replacing $w$ by $|w|$ preserves both equalities. We may
take $w\ge0$.

By \eqref{eq:k-inf}, $w$ minimizes the quotient over all
nonzero real functions in $H_\varepsilon$. For every
$v\in H_{\varepsilon,\mathbb R}$, $C(w+tv)>0$ for $t$ near zero and
$C'(w)[v]=4\int w^3v\,dx$. Thus
\begin{equation}\label{eq:el-derivation}
 \begin{aligned}
 0=\left.\frac{d}{dt}\right|_{t=0}
      \frac{A_{\omega,\varepsilon}(w+tv)}{\sqrt{C(w+tv)}}
  =\frac{2\langle(-\Delta+V_\varepsilon+\omega)w,\,v\rangle}{\sqrt{C(w)}}
    -\frac{2A_{\omega,\varepsilon}(w)}{C(w)^{3/2}}\int w^3v\,dx .
 \end{aligned}
\end{equation}
Since $C(w)=1$ and $A_{\omega,\varepsilon}(w)=k_{\omega,\varepsilon}$,
this yields the weak form of
\begin{equation}\label{eq:el-equation}
-\Delta w+(V_\varepsilon+\omega)w=k_{\omega,\varepsilon}\,w^3 .
\end{equation}

The weak equation extends to complex test functions by
considering their real and imaginary parts separately. From the local elliptic
regularity and the strong maximum principle, we have $w\in C^\infty$ and
$w>0$. Therefore $Q=\sqrt{k_{\omega,\varepsilon}}\,w$ is a positive solution of
\eqref{eq:quartic-stationary}.
\par For each nonzero $u\in H_\varepsilon$, the unique positive number $t$ with
$tu\in\mathcal N_{\omega,\varepsilon}$ satisfies
$t^2=A_{\omega,\varepsilon}(u)/C(u)$. Consequently
\[
 (E_\varepsilon+\omega M)(tu)
  =\frac{A_{\omega,\varepsilon}(u)^2}{2C(u)},\qquad
 \inf_{\mathcal N_{\omega,\varepsilon}}(E_\varepsilon+\omega M)
  =\frac12 k_{\omega,\varepsilon}^2.
\]
The constructed $Q$ attains this value.
\par Now let $Q$ be any positive Nehari minimizer.
Restrict $S=S_{\omega,\varepsilon}$ and $N=N_{\omega,\varepsilon}$
to the real-valued subspace $H_{\varepsilon,\mathbb R}$.
For $u\in\mathcal N_{\omega,\varepsilon}\cap H_{\varepsilon,\mathbb R}$,
\[
 N_{\omega,\varepsilon}'(u)[u]=-2C(u)<0,
 \qquad (E_\varepsilon+\omega M)'(u)[u]=0.
\]
Since $N'(Q)\ne0$, the Lagrange multiplier rule gives
$S'(Q)=\eta N'(Q)$. Testing with $Q$ yields $\eta=0$, hence $S'(Q)=0$.
As $N=S-\frac12 C$, we obtain $N'(Q)[h]=-2\int Q^3h\,dx$ for every
$h\in H_{\varepsilon,\mathbb R}$. Thus the real tangent space is
\begin{equation}\label{eq:tangent-space}
 T:=T_Q\bigl(\mathcal N_{\omega,\varepsilon}\cap H_{\varepsilon,\mathbb R}\bigr)
 =\ker N'(Q)
 =\Bigl\{h\in H_{\varepsilon,\mathbb R}:\int Q^3h\,dx=0\Bigr\}.
\end{equation}
The linear functional $h\mapsto\int Q^3h\,dx$ is nonzero. Its value at $Q$
is $\int Q^4dx>0$. Hence $T$ has
codimension one, and
\begin{equation}\label{eq:codim-one}
 H_{\varepsilon,\mathbb R}=T\oplus\mathbb R\,Q .
\end{equation}

For $h\in T$ and $t$ near zero, the Nehari projection is
the curve $\alpha(t)(Q+th)$. Here $\alpha(t)>0$ is defined by
\begin{equation}\label{eq:nehari-projection}
N\bigl(\alpha(t)(Q+th)\bigr)=0,\qquad \alpha(0)=1.
\end{equation}
The implicit function theorem gives a $C^2$ function $\alpha$ near zero because
$\partial_\alpha N(\alpha(Q+th))\big|_{(1,0)}
=\langle N'(Q),Q\rangle=-2\int Q^4dx\neq0$.
By differentiating \eqref{eq:nehari-projection} at $t=0$, we have
\begin{equation}\label{eq:alpha-prime}
\alpha'(0)\,\langle N'(Q),Q\rangle+\langle N'(Q),h\rangle=0.
\end{equation}
Since $h\in T$, it follows that
$\alpha'(0)=0$. Since $Q$ minimizes $S$ on
$\mathcal N_{\omega,\varepsilon}$, we have
\begin{equation}\label{eq:second-variation}
 \begin{aligned}
 0&\le\left.\frac{d^2}{dt^2}\right|_{t=0}
       S\bigl(\alpha(t)(Q+th)\bigr)\\
  &=S''(Q)[h,h]
   +\bigl\langle S'(Q),\,\alpha''(0)Q+2\alpha'(0)h\bigr\rangle\\
  &=S''(Q)[h,h]=2\mathfrak q_{\omega,\varepsilon}(h).
 \end{aligned}
\end{equation}
Here the pairing vanishes since $S'(Q)=0$.
For every $h\in H_{\varepsilon,\mathbb R}$, differentiating
$C(Q+th)=\int(Q+th)^4\,dx$ twice at $t=0$ gives
$C''(Q)[h,h]=12\int Q^2h^2\,dx$. Consequently,
\begin{equation}\label{eq:q-formula}
 S''(Q)[h,h]
 =2A_{\omega,\varepsilon}(h)-6\int Q^2h^2\,dx
 =2\mathfrak q_{\omega,\varepsilon}(h).
\end{equation}
Hence $\mathfrak q_{\omega,\varepsilon}\ge0$ on
$T$. Every two-dimensional real subspace intersects $T$
nontrivially, so the negative index is at most one. In the direction $Q$,
by the Nehari identity $A_{\omega,\varepsilon}(Q)=C(Q)$, it follows that
\begin{equation}\label{eq:q-negative}
\mathfrak q_{\omega,\varepsilon}(Q)
=A_{\omega,\varepsilon}(Q)-3\int Q^4\,dx
=-2\int Q^4\,dx<0 .
\end{equation}
Therefore, the negative index is exactly one. For a radial $Q$, the same
codimension argument and the same negative vector apply in the radial
subspace.
\end{proof}

\begin{lemma}
\label{lem:quartic-radial-symmetry}
For $\omega>-\lambda_0(\varepsilon)$,
each positive $H_\varepsilon$ solution of
\eqref{eq:quartic-stationary} is radial about the origin, and satisfies
$Q'(r)<0$ for $r>0$.
\end{lemma}

\begin{proof}
Let \(u\) be such a solution. Since \(u\in H^1(\mathbb{R}^2)\), it belongs locally to every finite \(L^p\); since \(V_{\varepsilon}\) is smooth, elliptic bootstrap makes \(u\) smooth. We perform a reflection argument in the \(x_1\)-direction. For \(\lambda\geq0\), let
\[
 \Sigma_\lambda=\{x_1>\lambda\},\quad
 x^\lambda=(2\lambda-x_1,x_2),\quad
 u_\lambda(x)=u(x^\lambda),\quad
 \eta_\lambda=(u-u_\lambda)_+\mathbf1_{\Sigma_\lambda},
\]
where \(\mathbf{1}_{\Sigma_\lambda}\) denotes the indicator function of
\(\Sigma_\lambda\). Note also that
$1+V_\varepsilon(x)\le C_\lambda(1+V_\varepsilon(x^\lambda))$.
The traces of $u$ and $u_\lambda$ agree on $x_1=\lambda$, so extending
their positive difference by zero gives $\eta_\lambda\in H_\varepsilon$.
Subtracting the reflected equation and testing by $\eta_\lambda$ yield
\begin{align*}
 A_{\omega,\varepsilon}(\eta_\lambda)
 &=\int_{\Sigma_\lambda}
       (u^2+uu_\lambda+u_\lambda^2)\eta_\lambda^2\,dx\\
 &\quad-\int_{\Sigma_\lambda}
       (V_\varepsilon(x)-V_\varepsilon(x^\lambda))u_\lambda\eta_\lambda\,dx
 \le3\int_{\{\eta_\lambda>0\}}u^2\eta_\lambda^2\,dx.
\end{align*}
Here $|x|\ge|x^\lambda|$ on $\Sigma_\lambda$, and on
$\{\eta_\lambda>0\}$ one has $0<u_\lambda<u$. All tests can first be cut off;
the weighted Cauchy--Schwarz and $L^4$ bounds justify passage to the limit.
By the coercivity and the $L^4$ embedding, we can obtain a constant $K>0$, independent of
$\lambda$, such that
\begin{equation}
 \|\eta_\lambda\|_{H_\varepsilon}^2
 \le K\left(\int_{\{\eta_\lambda>0\}}u^4\,dx\right)^{1/2}
                      \|\eta_\lambda\|_{H_\varepsilon}^2.
 \label{eq:quartic-reflection-smallness}
\end{equation}
For sufficiently large $\lambda$, the $L^4$ tail of $u$ makes the
coefficient smaller than 1, so $u\le u_\lambda$ on $\Sigma_\lambda$.

Let $\lambda_*$ be the infimum of the numbers $\lambda\ge0$ such that
this inequality holds for every plane with parameter $\mu\ge\lambda$.
For any $\mu>\lambda_*$ the defining set contains some
$\lambda<\mu$, so $u\le u_\mu$ on $\Sigma_\mu$.
Letting $\mu\downarrow\lambda_*$, we have $u\le u_{\lambda_*}$ on $\Sigma_{\lambda_*}$.
Suppose $\lambda_*>0$, and put $w=u_{\lambda_*}-u$. In this half-plane,
\[
 -\Delta w+
   (V_\varepsilon+\omega-u_{\lambda_*}^2-u_{\lambda_*}u-u^2)w
 =(V_\varepsilon(x)-V_\varepsilon(x^{\lambda_*}))u_{\lambda_*}>0.
\]
At an interior zero of $w\ge0$, we would have $-\Delta w\le0$,
contradicting the strictly positive right-hand side. Hence
\begin{equation}\label{eq:w-positive}
w>0\qquad\text{in }\Sigma_{\lambda_*}.
\end{equation}
Choose \(R>\lambda_*+1\) sufficiently large, and then
\(0<\delta<\min\{1,\lambda_*\}\) sufficiently small.
Set
\[
K_0:=\bigl\{x:\ |x|\leq R,\ x_1\geq\lambda_*+\delta\bigr\}.
\]
We choose these parameters so that
\begin{equation}\label{eq:u4-small}
\int_{\Sigma_{\lambda_*-\delta}\setminus K_0}u^4\,dx
\leq\int_{\{|x|>R\}}u^4\,dx
+\int_{\{|x|\leq R,\ |x_1-\lambda_*|<\delta\}}u^4\,dx
<K^{-2}.
\end{equation}
Here the first integral on the right is small by the integrability of \(u^4\), and
the second by the absolute continuity of the integral on the bounded strip.
With these choices, $K_0\neq\emptyset$.

By \eqref{eq:w-positive} and the compactness of \(K_0\),
\begin{equation}\label{eq:c0}
c_0:=\min_{K_0}w>0.
\end{equation}
Since the map $(\mu,x)\mapsto u(x^\mu)$ is uniformly continuous on the compact
set $[\lambda_*-\delta,\lambda_*+\delta]\times K_0$, there exists \(\delta_0\in(0,\delta)\) such that
\begin{equation}\label{eq:umu-close}
\sup_{K_0}|u_\mu-u_{\lambda_*}|<\frac{c_0}{2}
\qquad\text{for }|\mu-\lambda_*|<\delta_0.
\end{equation}
Hence
\begin{equation}\label{eq:umu-positive}
u_\mu-u
=
w+(u_\mu-u_{\lambda_*})
\geq c_0-\frac{c_0}{2}>0
\qquad\text{on }K_0
\end{equation}
for \(|\mu-\lambda_*|<\delta_0\).

\par For \(\mu\in(\lambda_*-\delta_0,\lambda_*)\), from
\eqref{eq:umu-positive}, we have
\begin{equation}\label{eq:bad-set}
\{\eta_\mu>0\}
\subset\Sigma_\mu\setminus K_0
\subset\Sigma_{\lambda_*-\delta}\setminus K_0.
\end{equation}
Consequently, \eqref{eq:u4-small} yields
\begin{equation}\label{eq:coefficient-small}
K\left(\int_{\{\eta_\mu>0\}}u^4\,dx\right)^{1/2}<1.
\end{equation}
Meanwhile, by \eqref{eq:quartic-reflection-smallness}, we have
\begin{equation}\label{eq:eta-estimate}
\|\eta_\mu\|_{H_\varepsilon}^2
\leq
K\left(\int_{\{\eta_\mu>0\}}u^4\,dx\right)^{1/2}
\|\eta_\mu\|_{H_\varepsilon}^2.
\end{equation}
Combining \eqref{eq:coefficient-small} and \eqref{eq:eta-estimate}, we have
\(\eta_\mu\equiv0\), which means that
\[
u\leq u_\mu\quad\text{on }\Sigma_\mu
\]
for every \(\mu\in(\lambda_*-\delta_0,\lambda_*)\). This contradicts the
definition of \(\lambda_*\) as the infimum over such reflection planes.
Therefore, \(\lambda_*=0\).
Applying the same moving-plane argument in the opposite direction
yields the reverse reflection inequality. Combining the two
inequalities at $\lambda=0$, we obtain
\begin{equation}\label{eq:reflection-equality}
u(x_1,x_2)=u(-x_1,x_2)\qquad\text{for all }x\in\mathbb R^2.
\end{equation}
Applying \eqref{eq:reflection-equality} in every direction
\(e\in\mathbb S^1\) yields symmetry across every line through the origin.
Thus, \(u\) is radial: \(u(x)=u(r)\), where \(r=|x|\). Moreover, for each
\(\lambda>0\) and \(x\in\Sigma_\lambda\), we have
\begin{equation}\label{eq:nonincreasing}
u(x)\leq u(x^\lambda),
\qquad
|x|>|x^\lambda|.
\end{equation}
For $0\le r_1<r_2$, take $x=(r_2,0)$ and
$\lambda=(r_1+r_2)/2$. Then $x^\lambda=(r_1,0)$, from
\eqref{eq:nonincreasing}, we have $u(r_2)\le u(r_1)$.

It remains to establish strict decrease. The radial form of
\eqref{eq:quartic-stationary} is
\begin{equation}\label{eq:radial-eq}
-u''-\frac1r u'+\bigl(V_\varepsilon(r)+\omega\bigr)u-u^3=0,
\qquad r>0.
\end{equation}
Suppose that \(u'(r_0)=0\) for some \(r_0>0\). Since \(u'\leq0\) on
\((0,\infty)\), the function \(u'\) attains a local maximum at \(r_0\), so
\begin{equation}\label{eq:second-third}
u''(r_0)=0,
\qquad
u'''(r_0)\leq0.
\end{equation}
By differentiating \eqref{eq:radial-eq} with respect to \(r\), we obtain
\begin{equation}\label{eq:radial-diff}
-u'''-\frac1r u''+\frac1{r^2}u'
+V_\varepsilon'(r)u+\bigl(V_\varepsilon(r)+\omega\bigr)u'-3u^2u'=0.
\end{equation}
At \(r=r_0\), all terms containing \(u'\) or \(u''\) vanish by
\eqref{eq:second-third}, and \eqref{eq:radial-diff} reduces to
\begin{equation}\label{eq:third-positive}
u'''(r_0)=V_\varepsilon'(r_0)u(r_0)
=\bigl(2r_0+4\varepsilon r_0^3\bigr)u(r_0)>0,
\end{equation}
since \(V_\varepsilon'(r)=2r+4\varepsilon r^3>0\) for \(r>0\) and
\(u>0\). This contradicts \eqref{eq:second-third}. Therefore,
\begin{equation}\label{eq:strict-decrease}
u'(r)<0\qquad\text{for all }r>0.
\end{equation}
\end{proof}

\subsection{The fixed-frequency branch and its Nehari characterization}

\begin{proposition}
\label{prop:quartic-fixed-frequency}
For each $\omega>-\lambda_0(\varepsilon)$, there is exactly one positive
solution $Q_{\omega,\varepsilon}\in H_\varepsilon$ of
\eqref{eq:quartic-stationary}. It is smooth, radial, strictly
decreasing, and a Nehari minimizer. Its real linearization
\[
 H_{\omega,\varepsilon}
 =-\Delta+V_\varepsilon+\omega-3Q_{\omega,\varepsilon}^2
\]
has negative index one and trivial kernel on the real radial space. When
$\omega\le-\lambda_0(\varepsilon)$,
there are no positive finite-energy solutions.
\end{proposition}

\begin{proof}
From Lemma~\ref{lem:quartic-nehari}, we have the existence of a positive Nehari
minimizer and the Morse index assertion. Lemma~\ref{lem:quartic-radial-symmetry}
applies to every positive finite-energy solution. The radial uniqueness
and radial kernel statement are proved independently in
Proposition~\ref{prop:quartic-radial-nondegeneracy} below, by checking the
full hypotheses of Fukaya's criteria, including the condition at infinity.
Thus the positive solution furnished by the Nehari construction is the
only positive solution.
\par Necessity of $\omega>-\lambda_0(\varepsilon)$ follows from
the eigenfunction test in Lemma~\ref{lem:quartic-form-compactness}.
\end{proof}

\par In the proofs of Lemmas~\ref{lem:quartic-branch}--\ref{lem:quartic-nonzero-slope},
with $\varepsilon>0$ fixed, we abbreviate
$Q_\omega=Q_{\omega,\varepsilon}$ and
$H_\omega=H_{\omega,\varepsilon}$ for all $\omega>-\lambda_0(\varepsilon)$.
All spaces and quadratic forms still contain the quartic potential.

\begin{lemma}\label{lem:quartic-branch}
The positive solution map belongs to
$C^1(( -\lambda_0(\varepsilon),\infty);H_{\varepsilon,\mathrm{rad},\mathbb R})$.
Let $v_\omega=\partial_\omega Q_{\omega,\varepsilon}$. Then
\begin{equation}\label{eq:quartic-branch-derivative}
 H_{\omega,\varepsilon}v_\omega=-Q_{\omega,\varepsilon},\qquad
 f_\varepsilon'(\omega)=2\int Q_{\omega,\varepsilon}v_\omega\,dx,
 \qquad f_\varepsilon(\omega)=M(Q_{\omega,\varepsilon}).
\end{equation}
Moreover, the derivative $f_\varepsilon'$ is continuous.
\end{lemma}

\begin{proof}
Firstly, we prove continuity of the actual positive branch. Set
\[
 A_{\omega,\varepsilon}(u)=\int\bigl(|\nabla u|^2+
 (V_\varepsilon+\omega)|u|^2\bigr)\,dx,
 \qquad C(u)=\int|u|^4\,dx,
 \qquad k_{\omega,\varepsilon}=\inf_{C(w)=1}A_{\omega,\varepsilon}(w).
\]
By the fixed-frequency construction above, we have a nonnegative minimizer
$w_\omega$ and $Q_\omega=\sqrt{k_{\omega,\varepsilon}}w_\omega$.
From the uniqueness of the positive fixed-frequency solution, it follows that the
nonnegative minimizer is unique. Indeed $C(Q_\omega)=k_{\omega,\varepsilon}^2$,
so the normalization also determines $w_\omega$.
\par Let $\omega_j\to\omega_0>-\lambda_0(\varepsilon)$.
Testing with $w_{\omega_0}$, we have
$\limsup k_{\omega_j,\varepsilon}\le k_{\omega_0,\varepsilon}$.
By \eqref{eq:quartic-form-coercivity}, the form $A_{\omega_j,\varepsilon}$ is uniformly coercive in
$H_\varepsilon$ for these frequencies, so $w_{\omega_j}$ is bounded.
Every subsequence has a further subsequence converging weakly in
$H_\varepsilon$, and strongly in $L^4$ to a nonnegative $w$ with $C(w)=1$.
Since its masses are bounded, we have
\[
 A_{\omega_0,\varepsilon}(w_{\omega_j})
  -A_{\omega_j,\varepsilon}(w_{\omega_j})
  =(\omega_0-\omega_j)M(w_{\omega_j})\longrightarrow0.
\]
Along this further subsequence, from the weak lower semicontinuity, we have
\[
 k_{\omega_0,\varepsilon}\le A_{\omega_0,\varepsilon}(w)
 \le\liminf_j k_{\omega_j,\varepsilon}
 \le\limsup_j k_{\omega_j,\varepsilon}\le k_{\omega_0,\varepsilon}.
\]
Thus $w=w_{\omega_0}$, and the squared norms defined by the coercive
form $A_{\omega_0,\varepsilon}$ converge. Weak convergence and convergence
of these norms imply strong convergence in $H_\varepsilon$.
The same reasoning applies to every subsequence; hence
$Q_{\omega_j}\to Q_{\omega_0}$ in $H_\varepsilon$.
\par On the real radial form space $X=H_{\varepsilon,\mathrm{rad},\mathbb R}$, we consider
\[
 F_\varepsilon(\omega,u)=-\Delta u+V_\varepsilon u+\omega u-u^3.
\]
Since $|\int u_1u_2u_3h|\le\prod_{i=1}^3\|u_i\|_4\|h\|_4$, this is a smooth map
from $\mathbb R\times X$ to the real dual $X^*$.
By coercivity and the Lax--Milgram theorem, the operator $T_{\omega,\varepsilon}=-\Delta+V_\varepsilon+\omega$
is an isomorphism from $X$ to $X^*$.
Multiplication by $Q_\omega^2$
is compact from $X$ to $X^*$.
Indeed, by
Lemma~\ref{lem:quartic-form-compactness}, $h_j\rightharpoonup h$ in $X$ implies $h_j\to h$ in $L^4$, and
$\|Q_\omega^2(h_j-h)\|_{X^*}\le C\|Q_\omega\|_4^2\|h_j-h\|_4$.
Therefore $H_\omega=T_{\omega,\varepsilon}-3Q_\omega^2$ is Fredholm
of index zero. By
Proposition~\ref{prop:quartic-radial-nondegeneracy}, its kernel in $X$ is trivial, so
$D_u F_\varepsilon(\omega,Q_\omega)=H_\omega$ is invertible.
\par The implicit function theorem yields a unique smooth local branch.
The continuity already proved places the actual positive solutions in
its uniqueness neighborhood, so the local branches agree and patch
together. 
By differentiating $F_\varepsilon(\omega,Q_\omega)=0$, we have
$H_\omega v_\omega=-Q_\omega$ in $X^*$. From the chain rule for $M$, we obtain
\eqref{eq:quartic-branch-derivative} and continuity of the derivative $f_\varepsilon'$.
\end{proof}

\subsection{Strict mass monotonicity, endpoints and the proof of Theorem~\ref{thm:quartic-main}}

We retain $s=r^2$ as the radial variable. The dilation identity
in Lemma~\ref{lem:quartic-moments} selects a second coordinate $B(s)$.
Set
\begin{equation}\label{eq:quartic-W-B}
 s=r^2,\qquad W(s)=s+\varepsilon s^2,\qquad
 B(s)=2\bigl(W(s)+sW'(s)\bigr)=4s+6\varepsilon s^2.
\end{equation}
Thus $B(r^2)=2V_\varepsilon(r)+rV_\varepsilon'(r)$.
At a hypothetical zero of $f_\varepsilon'$, the identity yields a
zero moment with weight $B(s)$. Together with the unweighted zero moment,
this permits any weight $aB(s)+b$, however, for \(\varepsilon>0\), this alone does not yield a moment with weight \(s\).

\begin{lemma}\label{lem:quartic-convexity}
For every $\omega>-\lambda_0(\varepsilon)$, set
$y(s)=Q_{\omega,\varepsilon}(\sqrt{s})$ and $w(s)=y(s)^2$.
Then, on $[0,\infty)$,
\[
 y'(s)<0,\qquad y''(s)>0,\qquad w'(s)<0,\qquad w''(s)>0.
\]
The function $g(t)=w(B^{-1}(t))$, $t\ge0$, is strictly convex.
\end{lemma}

\begin{proof}
Smooth radial elliptic regularity implies smoothness of $y$ up to $s=0$.
For completeness, restricting $Q_\omega$ to a line, we have a smooth even
function $b(r)$. Its Taylor expansion through order six has remainder
$R^{(j)}(r)=O(r^{8-j})$ for $0\le j\le3$. Applying
$\partial_s=(2r)^{-1}\partial_r$ to $R(\sqrt{s})$, we can obtain remainders
$O(s^{4-j})$. Thus $y\in C^3([0,\infty))$; from the higher finite Taylor
expansions, we have arbitrary regularity without an analyticity assumption.
Substituting $Q_\omega'(r)=2ry'(s)$ and
$Q_\omega''(r)=2y'(s)+4sy''(s)$ in \eqref{eq:radial-eq},
and then differentiating in $s$, we have
\begin{align}
 4(sy''+y')&=(W+\omega-y^2)y,\label{eq:quartic-y-ode}\\
 4s y'''+8y''&=(W+\omega-3y^2)y'+W'y.
 \label{eq:quartic-y-derivative}
\end{align}
By the independent strict radial decrease, we have  $y'(s)<0$ for $s>0$.
Let $a=y(0)>0$. Since $W(0)=0$, evaluation at zero implies
$4y'(0)=a(\omega-a^2)\le0$.
If equality holds, from \eqref{eq:quartic-y-derivative} and $W'(0)=1$,
we have $8y''(0)=a>0$, contradicting $y'(s)<0$ for small $s>0$.
Therefore $a^2>\omega$, and
\[
 8y''(0)=a\left[1+
 \frac{(\omega-3a^2)(\omega-a^2)}4\right]>0.
\]
If $s_0>0$ is the first zero of $y''$, then $y'''(s_0)\le0$ and
\[
 W(s_0)+\omega-y(s_0)^2=\frac{4y'(s_0)}{y(s_0)}<0.
\]
But from \eqref{eq:quartic-y-derivative} and
$W'(s_0)=1+2\varepsilon s_0>0$, we can obtain
\[
 4s_0y'''(s_0)
 =[W(s_0)+\omega-3y(s_0)^2]y'(s_0)+W'(s_0)y(s_0)>0.
\]
This contradiction proves $y''>0$. Hence
$w'=2yy'<0$ and $w''=2(y')^2+2yy''>0$.
Finally $B'(s)=4+12\varepsilon s>0$ and $B''(s)=12\varepsilon>0$,
so $B$ maps $[0,\infty)$ bijectively onto itself and
\begin{equation}\label{eq:quartic-weighted-convexity}
 g''(B(s))=
 \frac{w''(s)B'(s)-w'(s)B''(s)}{B'(s)^3}>0.
\end{equation}
This proves convexity in the coordinate selected by the dilation identity.
\end{proof}

\begin{lemma}\label{lem:quartic-moments}
Let $v=\partial_\omega Q_{\omega,\varepsilon}$. Then
\begin{align}
 \int Q_{\omega,\varepsilon}^3v\,dx
   &=\frac12M(Q_{\omega,\varepsilon})>0,\label{eq:quartic-cubic-moment}\\
 2\omega\int Q_{\omega,\varepsilon}v\,dx
  +\int B(|x|^2)Q_{\omega,\varepsilon}v\,dx&=0.
 \label{eq:quartic-weight-moment}
\end{align}
In particular $f_\varepsilon'(\omega)=0$ would imply
\begin{align}\label{eq:quartic-zero-moments}
 \int Q_{\omega,\varepsilon}v\,dx=0,\qquad
 \int B(|x|^2)Q_{\omega,\varepsilon}v\,dx=0.
\end{align}
\end{lemma}

\begin{proof}
On the real radial space, from \eqref{eq:quartic-branch-derivative}, we have $H_\omega v=-Q_\omega$, from \eqref{eq:quartic-stationary}, we obtain $H_\omega Q_\omega=-2Q_\omega^3$. By the symmetry, we have
\[
 -M(Q_\omega)=\langle H_\omega v,Q_\omega\rangle
 =\langle H_\omega Q_\omega,v\rangle=-2\int Q_\omega^3v\,dx.
\]
Let
$z=Q_\omega+x\cdot\nabla Q_\omega$ and
$D_\lambda h(x)=\lambda h(\lambda x)$.
From the exterior estimates proved in Appendix~\ref{app:quartic-fukaya}, we have $Q_\omega(r)=O(e^{-r^2/4})$,
$Q_\omega'(r)=O(r^3e^{-r^2/4})$ at infinity, and \(Q_\omega''\) is controlled by a polynomial multiplied by the same Gaussian. Consequently $z\in H_\varepsilon$.
For each $h\in H_\varepsilon$, by a change of variables, we have
\[
 \|D_\lambda h\|_{H_\varepsilon}^2
 =\lambda^2\|\nabla h\|_2^2+\|h\|_2^2
  +\lambda^{-2}\||x|h\|_2^2
  +\varepsilon\lambda^{-4}\||x|^2h\|_2^2.
\]
This bound is locally uniform in $\lambda>0$. By density of smooth
compactly supported functions, strong continuity of $\lambda\mapsto D_\lambda h$
extends from these functions to all $h\in H_\varepsilon$.
Therefore the pointwise identity
\[
 D_\lambda Q_\omega-Q_\omega=\int_1^\lambda t^{-1}D_tz\,dt
\]
holds as a Bochner integral in $H_\varepsilon$. Indeed, the integrand
is continuous in $H_\varepsilon$, and testing against compactly supported
smooth functions identifies the integral with the left-hand side.
Thus this dilation curve is $C^1$ in the form space, with derivative $z$
at $\lambda=1$. By direct substitution, we have
\begin{align*}
 F_\varepsilon(\omega,D_\lambda Q_\omega)
 ={}\bigl[(\lambda-\lambda^5)|x|^2
       +\varepsilon(\lambda-\lambda^7)|x|^4\bigr]Q_\omega(\lambda x)
 +\omega(\lambda-\lambda^3)Q_\omega(\lambda x).
\end{align*}
Set $X=H_{\varepsilon,\mathrm{rad},\mathbb R}$. By weighted
Cauchy--Schwarz, multiplication by $|x|^2$ and by $\varepsilon|x|^4$
defines bounded maps $X\to X^*$. Since
$Q_\omega(\lambda\,\cdot)=\lambda^{-1}D_\lambda Q_\omega\to Q_\omega$
in $X$ and each scalar coefficient vanishes at $\lambda=1$,
the difference quotient in $X^*$ at $\lambda=1$ yields
\begin{equation}\label{eq:quartic-dilation-linearization}
 H_\omega z=-2\omega Q_\omega-4|x|^2Q_\omega
                 -6\varepsilon|x|^4Q_\omega
            =-[2\omega+B(|x|^2)]Q_\omega.
\end{equation}
By differentiating $M(D_\lambda Q_\omega)=M(Q_\omega)$ at $\lambda=1$,
we have $\int Q_\omega z \,dx=0$. Pairing the equation for $v$ with $z$, we obtain
\[
 0=-\int Q_\omega z \,dx
 =\langle H_\omega v,z\rangle
 =-2\omega\int Q_\omega v \,dx-\int B(|x|^2)Q_\omega v \,dx.
\]
This proves \eqref{eq:quartic-weight-moment}.
All integrals are absolutely convergent: $Q_\omega v\in L^1$,
$Q_\omega^3v\in L^1$ by the $L^4$ embedding, and
\[
 \int B(|x|^2)|Q_\omega v|\,dx
 \le 6\int V_\varepsilon|Q_\omega v|\,dx
 \le6\|V_\varepsilon^{1/2}Q_\omega\|_2
       \|V_\varepsilon^{1/2}v\|_2<\infty.
\]
If $f_\varepsilon'(\omega)=0$, from \eqref{eq:quartic-branch-derivative},
we have $\int Q_\omega v\,dx=0$. Substitution into
\eqref{eq:quartic-weight-moment}, we can obtain \eqref{eq:quartic-zero-moments}.
\end{proof}

\begin{lemma}\label{lem:quartic-nonzero-slope}
$f_\varepsilon'(\omega)\ne0$ for every
$\omega>-\lambda_0(\varepsilon)$.
\end{lemma}

\begin{proof}
Suppose $f_\varepsilon'(\omega)=0$ and let
$v=\partial_\omega Q_{\omega,\varepsilon}$. Then
\eqref{eq:quartic-cubic-moment} and \eqref{eq:quartic-zero-moments} hold.
By Lemma~\ref{lem:quartic-branch}, we have $v\in H_{\varepsilon,\mathrm{rad},\mathbb R}$.
Since both sides are unchanged
by averaging the test function over rotations, the weak equation $H_\omega v=-Q_\omega$ holds against arbitrary
smooth compactly supported test functions. By the local elliptic regularity
and bootstrapping, it follows that the smoothness of $v$.
\par We use the positive component argument of
Fukaya, Ikeda and Kikuchi~\cite{fik}.
The positive set of $v$ has at most one connected interval in $r\in(0,\infty)$.
Indeed, for two distinct positive components $I_1,I_2$, define
$v_j(x)=v(|x|)\mathbf1_{I_j}(|x|)$.
At each positive finite endpoint the trace of $v$ is zero; gluing at
these circles, we have
$\nabla v_j=\mathbf1_{I_j}(|x|)\nabla v$ almost everywhere.
The interval starting at zero corresponds to a ball; no zero trace condition is required at the single point \(x=0\). Therefore,
\[
 \int\bigl(|\nabla v_j|^2+(1+V_\varepsilon)v_j^2\bigr)\,dx
 \le\|v\|_{H_\varepsilon}^2,
 \qquad v_j\in H_\varepsilon.
\]
For an unbounded component, this assertion can also be obtained by radial
cutoffs $\chi_R$ equal to one on $|x|\le R$, vanishing for
$|x|\ge2R$, and satisfying $|\nabla\chi_R|\le C/R$. Indeed,
\[
 \|(1-\chi_R)v_j\|_{H_\varepsilon}^2
 \le C\int_{|x|>R}\bigl(|\nabla v|^2+(1+V_\varepsilon)v^2\bigr)\,dx
    +\frac C{R^2}\int_{R<|x|<2R}v^2\,dx\longrightarrow0.
\]
Testing $H_\omega v=-Q_\omega$ with $v_j$, we have
$\mathfrak q_{\omega,\varepsilon}(v_j)
=\langle H_\omega v,v_j\rangle=-\int Q_\omega v_j\,dx<0$.
The mixed form vanishes since $v_1v_2=0$ and
$\nabla v_1\cdot\nabla v_2=0$ almost everywhere.
Their span would be a two-dimensional negative subspace, contrary to
Lemma~\ref{lem:quartic-nehari} and Proposition~\ref{prop:quartic-fixed-frequency}.
\par The positive cubic moment \eqref{eq:quartic-cubic-moment} ensures a nonempty positive set, hence it is a single interval \((r_1,r_2)\), with \(0\leq r_1<r_2\leq\infty\). Moreover, \(v>0\) inside the interval and \(v\leq0\) at all other positive radii.
 We check every endpoint case.
\begin{enumerate}
\item If $r_1=0$, $r_2=\infty$, then $\int Q_\omega v>0$, a contradiction.
\item If $r_1=0$, $r_2<\infty$, strict increase of $B$ yields
$\int[B(|x|^2)-B(r_2^2)]Q_\omega v<0$: the integrand is negative
inside the ball and nonpositive outside. Both zero moments make this
integral zero, a contradiction.
\item If $r_1>0$, $r_2=\infty$, the analogous integral
$\int[B(|x|^2)-B(r_1^2)]Q_\omega v>0$ again contradicts those moments.
Indeed, the integrand is nonnegative for $r<r_1$
and strictly positive for $r>r_1$.
\item If $0<r_1<r_2<\infty$, let $t_j=B(r_j^2)$ and
write $g(t)=Q_\omega(\sqrt{B^{-1}(t)})^2$ as in
Lemma~\ref{lem:quartic-convexity}. Define
\[
 \ell(t)=g(t_1)+\frac{g(t_2)-g(t_1)}{t_2-t_1}(t-t_1).
\]
From the strict convexity of Lemma~\ref{lem:quartic-convexity}, we obtain
$g-\ell<0$ on $(t_1,t_2)$ and $g-\ell>0$ outside $[t_1,t_2]$.
For $t<t_1$ the exterior inequality follows by writing $t_1$
as a strict convex combination of $t$ and $t_2$, and for $t>t_2$
by writing $t_2$ as a strict convex combination of $t_1$ and $t$.
Since $B$ is strictly increasing, $g(B(r^2))=Q_\omega(r)^2$
lies below the chord precisely for $r_1<r<r_2$.
Multiplication by $Q_\omega v$ yields
\[
 \int[Q_\omega^2-\ell(B(|x|^2))]Q_\omega v\,dx<0.
\]
By Lemma~\ref{lem:quartic-moments}, it follows that the integral is finite.
Since $\ell$ is affine, the two zero moments of \eqref{eq:quartic-zero-moments} annihilate its contribution.
This implies $\int Q_\omega^3v<0$, contradicting
\eqref{eq:quartic-cubic-moment}.
\end{enumerate}
\end{proof}

\begin{lemma}\label{lem:quartic-order}
For each $0<m<m_q$, choose any positive minimizer $Q_{m,\varepsilon}$
and its multiplier $\omega_{m,\varepsilon}$. For every $0<n<m_q$,
\begin{equation}
 d_{n,\varepsilon}\le d_{m,\varepsilon}
       -\omega_{m,\varepsilon}(n-m)
       -\frac{C(Q_{m,\varepsilon})}{2m^2}(n-m)^2.
 \label{eq:quartic-support-inequality}
\end{equation}
In particular, if \(0<m_1<m_2<m_q\), then any positive minimizers \(Q_1,Q_2\) at the two masses, together with their multipliers \(\omega_1,\omega_2\), satisfy
\begin{equation}
 \omega_2-\omega_1\ge(m_2-m_1)
 \left(\frac{C(Q_1)}{2m_1^2}+\frac{C(Q_2)}{2m_2^2}\right)>0.
 \label{eq:quartic-multiplier-order}
\end{equation}
\end{lemma}

\begin{proof}
The competitor $\sqrt{n/m}\,Q_{m,\varepsilon}$ has mass $n$, and
the potential energy is quadratic in its amplitude. Hence
\begin{align*}
 d_{n,\varepsilon}
 &\le\frac nm d_{m,\varepsilon}
      -\frac12\left(\frac{n^2}{m^2}-\frac nm\right)
                    C(Q_{m,\varepsilon}).
\end{align*}
Let $n=m+\delta$. By \eqref{eq:quartic-energy-identities},
the coefficient of $\delta$ in the expansion of
the right-hand side is
\[
 \frac{d_{m,\varepsilon}-C(Q_{m,\varepsilon})/2}{m}
 =-\omega_{m,\varepsilon}.
\]
Since the quadratic term is
$-C(Q_{m,\varepsilon})\delta^2/(2m^2)$, we can prove
\eqref{eq:quartic-support-inequality}.
Apply this inequality at $(m,n)=(m_1,m_2)$ and then at
$(m,n)=(m_2,m_1)$. Adding and dividing by $m_2-m_1>0$, we can prove
\eqref{eq:quartic-multiplier-order}.
\end{proof}

\begin{lemma}\label{lem:quartic-endpoints}
For the fixed $\varepsilon>0$,
\begin{equation}
 d_{m,\varepsilon}\ge2m\sqrt{1-m/m_q}>0,\qquad
 \lim_{m\downarrow0}\frac{d_{m,\varepsilon}}m=\lambda_0(\varepsilon),
 \qquad \lim_{m\uparrow m_q}d_{m,\varepsilon}=0.
 \label{eq:quartic-energy-endpoints}
\end{equation}
For any chosen positive minimizer and its multiplier,
\begin{equation}
 \lim_{m\downarrow0}\omega_{m,\varepsilon}=-\lambda_0(\varepsilon),
 \qquad
 \lim_{m\uparrow m_q}\omega_{m,\varepsilon}=+\infty.
 \label{eq:quartic-multiplier-endpoints}
\end{equation}
\end{lemma}

\begin{proof}
Let $\eta=1-m/m_q>0$. From
\eqref{eq:quartic-mass-coercivity}, the AM--GM
inequality, and the uncertainty inequality~\eqref{eq:uncertainty}, it follows that every
$u$ of mass $m$ satisfies
\begin{align*}
 E_\varepsilon(u)
 &\ge\eta\int|\nabla u|^2\,dx+\int|x|^2|u|^2\,dx
                       +\varepsilon\int|x|^4|u|^2\,dx\\
 &\ge2\sqrt\eta
        \left(\int|\nabla u|^2\,dx\right)^{1/2}
        \left(\int|x|^2|u|^2\,dx\right)^{1/2}
 \ge2m\sqrt\eta.
\end{align*}
By taking the infimum, we can prove the first assertion.
For small mass, the stronger linear comparison
\[
 E_\varepsilon(u)\ge\eta A_\varepsilon(u)
                    \ge\eta\lambda_0(\varepsilon)m
\]
and the test function $\sqrt m\,g_\varepsilon$ with $M(g_\varepsilon)=1$ yield
\[
 \left(1-\frac m{m_q}\right)\lambda_0(\varepsilon)m
 \le d_{m,\varepsilon}
 \le\lambda_0(\varepsilon)m-\frac{m^2}{2}C(g_\varepsilon).
\]
Dividing by $m$, we can prove the limit at zero.
\par For the critical endpoint, we introduce the finite constants
\[
 B_q=\int|x|^2q^2\,dx>0,\qquad
 D_q=\int|x|^4q^2\,dx>0.
\]
Their finiteness follows from the exponential decay of the free ground
state. By testing \eqref{eq:q} with $q$ and using the two-dimensional
Pohozaev identity, we have
$\int|\nabla q|^2\,dx+m_q=C(q)$ and $m_q=C(q)/2$, respectively.
Thus $\int|\nabla q|^2\,dx=m_q$.
The function
$u_\tau(x)=\sqrt{m/m_q}\,\tau q(\tau x)$ belongs to $H_\varepsilon$
and has mass $m$. Its energy is exactly
\[
 E_\varepsilon(u_\tau)
 =\frac m{m_q}\left(\eta m_q\tau^2+B_q\tau^{-2}
                                  +\varepsilon D_q\tau^{-4}\right).
\]
Choose $\tau^4=B_q/(\eta m_q)$. Then the first two terms are equal to
\(\sqrt{\eta m_qB_q}\), while the quartic potential term
$\varepsilon\eta m_qD_q/B_q$ is of lower order for fixed $\varepsilon$. Consequently,
\begin{equation}
 0<d_{m,\varepsilon}
 \le 2m\sqrt{\frac{B_q}{m_q}\left(1-\frac m{m_q}\right)}
    +\varepsilon m\left(1-\frac m{m_q}\right)\frac{D_q}{B_q}
 \longrightarrow0\qquad(m\uparrow m_q).
 \label{eq:quartic-critical-upper-bound}
\end{equation}
For the first multiplier limit, take $n=2m<m_q$ in
\eqref{eq:quartic-support-inequality} and discard its negative quadratic
term. Then
\[
 -\lambda_0(\varepsilon)<\omega_{m,\varepsilon}
 \le-\frac{d_{2m,\varepsilon}-d_{m,\varepsilon}}m
 \longrightarrow-\lambda_0(\varepsilon).
\]
Indeed, from \eqref{eq:quartic-energy-endpoints}, we have
\[
 -\frac{d_{2m,\varepsilon}-d_{m,\varepsilon}}{m}
 =\frac{d_{m,\varepsilon}}m-2\frac{d_{2m,\varepsilon}}{2m}
 \longrightarrow-\lambda_0(\varepsilon).
\]
This proves the first formula of \eqref{eq:quartic-multiplier-endpoints}.
\par For the upper endpoint, fix $0<n<m_q$ and let $n<m\uparrow m_q$.
By the same support inequality, we have
\[
 \omega_{m,\varepsilon}
       \ge\frac{d_{n,\varepsilon}-d_{m,\varepsilon}}{m-n}.
\]
Thus, we have
\[
 \liminf_{m\uparrow m_q}\omega_{m,\varepsilon}
 \ge\frac{d_{n,\varepsilon}}{m_q-n}
 \ge\frac{2n}{\sqrt{m_q}\sqrt{m_q-n}}.
\]
Letting $n\uparrow m_q$ gives the second formula of \eqref{eq:quartic-multiplier-endpoints}.
\end{proof}

\begin{remark}
At $m=m_q$, the sharp Gagliardo--Nirenberg inequality gives
$E_\varepsilon(u)\geq\int V_\varepsilon|u|^2\,dx>0$ for every nonzero
admissible $u$, whereas $u_\tau=\tau q(\tau\cdot)$ satisfies
\[
E_\varepsilon(u_\tau)
=B_q\tau^{-2}+\varepsilon D_q\tau^{-4}\longrightarrow0
\qquad\text{as }\tau\to\infty.
\]
Hence the constrained infimum is zero and is not attained. For $m>m_q$,
take $u_\tau(x)=\sqrt{m/m_q}\,\tau q(\tau x)$, which has mass $m$.
From the same change of variables as in Lemma~\ref{lem:quartic-endpoints}, we have
\[
 E_\varepsilon(u_\tau)
 =\frac{m}{m_q}\left((m_q-m)\tau^2+B_q\tau^{-2}
                              +\varepsilon D_q\tau^{-4}\right)
 \longrightarrow-\infty\qquad(\tau\to\infty).
\]
Thus the constrained infimum is $-\infty$. These conclusions concern
minimization. Excluding all positive solutions at and above $m_q$,
we require the range of the mass map, which will be established below.
\end{remark}

\begin{proof}[Proof of Theorem~\ref{thm:quartic-main}]

\noindent\textbf{(i)}
The preceding fixed-frequency analysis proves existence, uniqueness,
radial decrease and the stated nondegeneracy independently of mass
monotonicity. In particular, Proposition~\ref{prop:quartic-full-nondegeneracy}
extends the radial kernel identity to all real perturbations by angular
decomposition. By
Lemma~\ref{lem:quartic-nehari}, the index on the full real space is one, since Proposition~\ref{prop:quartic-fixed-frequency}
identifies $Q_{\omega,\varepsilon}$ as a Nehari minimizer.
Lemma~\ref{lem:quartic-branch} yields the $C^1$ branch.
\par \textbf{(ii)} Lemmas~\ref{lem:quartic-convexity}--\ref{lem:quartic-nonzero-slope}
show that its continuous mass derivative never vanishes on the connected
interval $(-\lambda_0(\varepsilon),\infty)$. Consequently the derivative
has one constant sign on this interval.
\par Choose $0<m_1<m_2<m_q$. For $j=1,2$, take any positive
energy minimizer $Q_j$ of mass $m_j$ and denote its multiplier by
$\omega_j$, as in Proposition~\ref{prop:quartic-mass-existence}.
From Lemma~\ref{lem:quartic-order}, we have $\omega_1<\omega_2$.
Uniqueness at fixed frequency yields $Q_j=Q_{\omega_j,\varepsilon}$
and hence $f_\varepsilon(\omega_j)=m_j$.
The mean value theorem yields a point in \((\omega_1,\omega_2)\) at which \(f_{\varepsilon}'>0\). Since \(f_{\varepsilon}'\) has a constant sign, it is therefore positive everywhere.
\par Take any positive minimizers corresponding to \(m_j\downarrow0\). From Lemma~\ref{lem:quartic-endpoints}, it follows that the multipliers tend to \(-\lambda_0(\varepsilon)\), and from the uniqueness at fixed frequency, we have
$f_\varepsilon(\omega_j)=m_j\to0$. Since $f_\varepsilon$ is strictly increasing, its full left endpoint limit is 0. Similarly, by \(m_j\uparrow m_q\), we have \(\omega_j\to\infty\) and $f_\varepsilon(\omega_j)=m_j\to m_q$. So the right endpoint limit is \(m_q\). Hence \(f_{\varepsilon}\) is a bijection onto \((0,m_q)\), and the inverse function theorem makes it a \(C^1\) diffeomorphism.
\par \textbf{(iii)} Fix \(m\in(0,m_q)\).
By Lemma~\ref{lem:quartic-form-compactness}, any positive normalized solution $Q$ of mass $m$ has frequency
$\omega>-\lambda_0(\varepsilon)$ .
Thus $Q=Q_{\omega,\varepsilon}$ and $f_\varepsilon(\omega)=m$.
Injectivity yields $\omega=\omega_{m,\varepsilon}=f_\varepsilon^{-1}(m)$,
so $Q=Q_{\omega_{m,\varepsilon},\varepsilon}$.
Such a solution exists because
the constrained minimum is attained. Therefore, it is both the unique positive normalized solution and the unique positive minimizer. The same reasoning and the range of $f_\varepsilon$ exclude positive finite-energy solutions of mass $m\ge m_q$.
\par By Proposition~\ref{prop:quartic-mass-existence}, each
complex energy minimizer is a constant phase multiple of this positive
minimizer. Conversely, constant phases preserve mass and energy. Thus
$S_{m,\varepsilon}=\{e^{i\theta}Q_{\omega_{m,\varepsilon},\varepsilon}:
\theta\in\mathbb R\}$.
\par Conversely, for every \(\omega>-\lambda_0(\varepsilon)\), let $m=f_{\varepsilon}(\omega)\in(0,m_q),$
and take a positive minimizer of mass \(m\). Its multiplier \(\widetilde\omega\) satisfies $f_{\varepsilon}(\widetilde\omega)=m=f_{\varepsilon}(\omega).$
By the injectivity, we have $\widetilde\omega=\omega$, and fixed-frequency
uniqueness identifies the minimizer with $Q_{\omega,\varepsilon}$.
\par \textbf{(iv)} Finally, the mass-parametrized positive solution is $C^1$ in
$H_\varepsilon$. From the stationary equation, we have
$E_\varepsilon'(Q_m)=-\omega_{m,\varepsilon}M'(Q_m)$ in the real dual
space, where $Q_m=Q_{\omega_{m,\varepsilon},\varepsilon}$ in this
paragraph. Let $\dot Q_m=\partial_m Q_m$. Differentiating $M(Q_m)=m$ yields
$M'(Q_m)[\dot Q_m]=1$.
Using $d_{m,\varepsilon}=E_\varepsilon(Q_m)$ and
$\omega_{m,\varepsilon}=f_\varepsilon^{-1}(m)$ yields
\[
 \frac{d}{dm}d_{m,\varepsilon}=-\omega_{m,\varepsilon},\qquad
 \frac{d^2}{dm^2}d_{m,\varepsilon}
    =-\frac1{f_\varepsilon'(\omega_{m,\varepsilon})}<0.
\]
Since the second formula is continuous, $d_{m,\varepsilon}$ is $C^2$.
The two energy limits follow from \eqref{eq:quartic-energy-endpoints}
in Lemma~\ref{lem:quartic-endpoints}.
\par This completes the proof of Theorem~\ref{thm:quartic-main}.
\end{proof}

\begin{remark}[Nehari characterization of constrained minimizers]
\label{rem:nehari-characterization}
For either trap, let $Q_m$ be the positive energy minimizer of mass
$m\in(0,m_q)$ with multiplier $\omega_m$. We omit the subscript
$\varepsilon$ in the quartic case. Then $Q_m\in\mathcal N_{\omega_m}$
and $S_{\omega_m}(Q_m)=d_m+\omega_m m=\tfrac12\int Q_m^4\,dx>0$.
For $u\in\mathcal N_{\omega_m}$, set $t=\sqrt{m/M(u)}$. Since $M(tu)=m$,
we have
\[
 S_{\omega_m}(u)-S_{\omega_m}(Q_m)
 =\frac12(1-t^2)^2\int |u|^4\,dx+E(tu)-d_m\ge0.
\]
Equality holds if and only if $t=1$ and $E(u)=d_m$. Thus, by
Theorems~\ref{thm:normalized} and~\ref{thm:quartic-main}\textup{(iii)},
the minimizers of $S_{\omega_m}$ on $\mathcal N_{\omega_m}$ are precisely
the constant phase multiples of $Q_m$. For the relation between action
and energy ground states, see \cite[Theorem~1.3]{dovetta}.
\end{remark}

\begin{remark}[Dependencies and scope] \label{rem:quartic-dependencies}
We obtain continuity of the positive branch from compactness and
fixed-frequency uniqueness. Real radial nondegeneracy then yields
differentiability. We exclude zero slope by combining the Morse index
one property, strict convexity in $B$, and the moment identities.
Amplitude comparisons determine the sign of the slope. Endpoint
estimates determine the range of the mass map.
Injectivity of the mass map and fixed-frequency
uniqueness then imply uniqueness of the positive normalized stationary
solution.
These results hold for each fixed \(\varepsilon>0\). We do not assert
uniformity in \(\varepsilon\) or at the frequency endpoints.
Section~\ref{sec:orbital-stability} concerns only the harmonic evolution.
The present section establishes elliptic results for the quartic trap.
\par
\end{remark}


\appendix

\section{Verification of real radial nondegeneracy}
\label{app:radial-nondegeneracy}

This appendix verifies the hypotheses of the general radial criterion in
Fukaya~\cite{fukaya}. In both appendices, references to equations,
conditions and theorems in that paper follow the author's version
(arXiv:1903.10227v2). Although that paper concerns an inverse-power
potential, its Theorem~4.1 applies to the general weighted equation considered
there. Only this general criterion is used below.

\begin{proposition}\label{prop:radial-nondegeneracy}
For every $\omega>-2$, the real radial linearization satisfies
\[
 \ker\bigl(H_\omega:H_{\mathrm{rad},\mathbb R}
             \longrightarrow H_{\mathrm{rad},\mathbb R}^{*}\bigr)=\{0\},
 \qquad H_\omega=-\Delta+|x|^2+\omega-3Q_\omega^2.
\]
Here $H_{\mathrm{rad},\mathbb R}$ denotes the real radial subspace of $H$.
\end{proposition}

\begin{proof}
Fix $\omega>-2$. Subscripts $\mathrm F$ distinguish the auxiliary functions
in the cited criterion from the notation used in the main text. We choose
\[
 p=3,\qquad \rho_{\mathrm F}=\frac1{2\pi},\qquad
 f_{\mathrm F}(r)=r,\qquad g_{\mathrm F}(r)=\omega+r^2,
 \qquad h_{\mathrm F}(r)=1.
\]
The normalization satisfies the convention
$f_{\mathrm F}=|\mathbb S^1|r\rho_{\mathrm F}$ in Section~4 of
\cite{fukaya}. The corresponding radial equation is exactly
\[
 Q''+\frac1rQ'-(\omega+r^2)Q+Q^3=0.
\]

The auxiliary coefficients in the criterion are
\begin{align*}
 a_{\mathrm F}
 =f_{\mathrm F}^{2(p+1)/(p+3)}h_{\mathrm F}^{-2/(p+3)}=r^{4/3},\;\;
 b_{\mathrm F}
 =-\frac12a_{\mathrm F}'+\frac{f_{\mathrm F}'}{f_{\mathrm F}}a_{\mathrm F}
   =\frac13r^{1/3},
\end{align*}
\begin{align*}
c_{\mathrm F}
 =-b_{\mathrm F}'+\frac{f_{\mathrm F}'}{f_{\mathrm F}}b_{\mathrm F}
   =\frac29r^{-2/3},\;\;
 G_{\mathrm F}
 =b_{\mathrm F}g_{\mathrm F}+\frac12c_{\mathrm F}'
                  -\frac12(a_{\mathrm F}g_{\mathrm F})'
   =-\frac{r^{-5/3}}{27}(2+9\omega r^2+36r^4),
\end{align*}
\begin{align*}
D_{\mathrm F}
 =b_{\mathrm F}^2-a_{\mathrm F}(c_{\mathrm F}-a_{\mathrm F}g_{\mathrm F})
   =r^{2/3}\left(-\frac19+\omega r^2+r^4\right).
\end{align*}
The functions controlling the behavior at the origin satisfy
\begin{align*}
 U_{\mathrm F}(r)
 =\frac1r\int_0^r\tau\bigl(|\omega+\tau^2|+1\bigr)\,d\tau
   \le\frac{|\omega|+1}{2}r+\frac14r^3=O(r),\;
 V_{\mathrm F}(r)=\frac1r\int_0^r\tau\,d\tau=\frac r2.
\end{align*}
We now check all nine hypotheses, with their numbering retained from
\cite{fukaya}.
\paragraph{Conditions (I)--(V).}
For (I), $f_{\mathrm F},h_{\mathrm F}$ are positive and smooth on
$(0,\infty)$, and $g_{\mathrm F}$ is smooth. \\
For (II), fix $R>0$. Near zero,
\[
 f_{\mathrm F}(|g_{\mathrm F}|+h_{\mathrm F})=O(r),\qquad
 f_{\mathrm F}(|g_{\mathrm F}|+h_{\mathrm F})
      \int_r^R\frac{d\sigma}{f_{\mathrm F}(\sigma)}
       =O\bigl(r\log(R/r)\bigr).
\]
Both expressions are integrable on $(0,R)$, whereas
$\int_0^R f_{\mathrm F}^{-1}\,dr=\infty$. Thus all three parts of (II)
hold. Condition (III) follows from
\[
 a_{\mathrm F}U_{\mathrm F}V_{\mathrm F}=O(r^{10/3})\longrightarrow0,
 \qquad b_{\mathrm F}V_{\mathrm F}=\frac16r^{4/3}\longrightarrow0.
\]
For (IV), we use alternative (a):
\[
 b_{\mathrm F}U_{\mathrm F}=O(r^{4/3})\longrightarrow0,\qquad
 c_{\mathrm F}-a_{\mathrm F}g_{\mathrm F}
  =\frac29r^{-2/3}-r^{4/3}(\omega+r^2)\longrightarrow+\infty.
\]
The nonnegative lower-limit condition in (IVa) permits $+\infty$.\\
For (V), $G_{\mathrm F}<0$ near zero, so its negative part is not identically
zero. We use alternative (b). If $G_{\mathrm F}(r)=0$, then
\[
 \omega r^2=-\frac29-4r^4,
 \qquad D_{\mathrm F}(r)=r^{2/3}\left(-\frac13-3r^4\right)<0.
\]
Consequently $\{r>0:G_{\mathrm F}(r)=0,\ D_{\mathrm F}(r)>0\}$ is empty.
This verification does not require $G_{\mathrm F}$ to have a constant sign.

\paragraph{Conditions (VI)--(VIII).}
For this paragraph, let
\[
 T(u)=\int_{\mathbb R^2}(|\nabla u|^2+|x|^2|u|^2)\,dx,
 \qquad A_\omega(u)=T(u)+\omega M(u).
\]

In order to prove the density of $C_c^\infty(\mathbb R^2)$ in $H$, we take a smooth
radial cutoff $\chi_R$ equal to one on $|x|\le R$, which supported in
$|x|\le 2R$, and satisfies $|\nabla\chi_R|\le C/R$. By integrability of the tails and
$\|u\nabla\chi_R\|_2\le CR^{-1}\|u\|_2$, we have $\chi_Ru\to u$ in $H$. For fixed $R$, since the weight is bounded on the common
compact support,  mollification
yields convergence in $H$ . Radial mollifiers preserve radial symmetry.
Integrating by parts for these approximants and passing to the limit, we have
\[
 0\le\int_{\mathbb R^2}|\nabla u+xu|^2\,dx=T(u)-2M(u).
\]
It follows that $\|u\|_H^2=T(u)+M(u)\le3T(u)/2$ and
\begin{equation}\label{eq:appendix-form-equivalence}
 \frac23\min\left\{1,1+\frac\omega2\right\}\|u\|_H^2
 \le A_\omega(u)\le(1+|\omega|)\|u\|_H^2.
\end{equation}
Thus the completion $X_\rho$ in the cited theorem is $H_{\mathbb R}$ with
an equivalent norm; its radial subspace $X$ is $H_{\mathrm{rad},\mathbb R}$.
The corresponding space $L$ is radial $L^4$ with a constant multiple of
its usual norm. The first norm comparison required by (VI) follows from
\eqref{eq:appendix-form-equivalence} and the continuous embedding
$H\hookrightarrow L^4$. For the second comparison, use
\[
 \int_{\mathbb R^2}\bigl(|\nabla u|^2+|\omega+|x|^2|\,|u|^2\bigr)\,dx
 \le T(u)+|\omega|M(u)\le(1+|\omega|)\|u\|_H^2.
\]
Together with the positive lower bound in
\eqref{eq:appendix-form-equivalence}, this proves that both infima of norm
ratios in (VI) are strictly positive.\\
For (VII), choose alternative (a). From Lemma~\ref{lemma:compact-embedding},
we can obtain the compactness of $H\hookrightarrow L^4$, hence we have the compactness of $X\hookrightarrow L$.\\
For (VIII), any real weak solution in $H_{\mathbb R}$ near the origin satisfies
\[
 -\Delta u=u^3-(\omega+|x|^2)u.
\]
From the two-dimensional local Sobolev embeddings, it follows that the right-hand side lies in $L^p_{\mathrm{loc}}$ for every finite $p$. By local elliptic regularity, we have $u\in W^{2,p}_{\mathrm{loc}}$ for $1<p<\infty$. Taking $p>2$, we obtain the continuity at the origin. Further bootstrapping yields smoothness.
\paragraph{Condition (IX).}
This condition concerns every positive finite-energy exterior solution.
Let $u\in H_{\mathrm{rad},\mathbb R}\cap C^2(\mathbb R^2\setminus\{0\})
\cap C(\mathbb R^2)$ be positive and solve the stationary equation outside
a ball. The radial $H^1$ estimate implies $u(r)\to0$. For sufficiently large
$R$, set
\[
 V(r)=r^2+\omega-u(r)^2\ge\frac12r^2\qquad(r\ge R).
\]
For $b(r)=e^{-r^2/4}$, direct differentiation yields
\[
 \left(-\frac{d^2}{dr^2}-\frac1r\frac d{dr}+V(r)\right)b
 =\left(1-\frac14r^2+V(r)\right)b
 \ge\left(1+\frac14r^2\right)b>0.
\]
Choose $C$ such that $Cb(R)\ge u(R)$. Both functions tend to zero at infinity.
If $u-Cb$ were positive somewhere, it would attain a positive interior
maximum, contradicting the differential inequality
$(-\partial_r^2-r^{-1}\partial_r+V)(u-Cb)<0$. Hence
\[
 0<u(r)\le Ce^{-r^2/4}\qquad(r\ge R).
\]
Since $(ru')'=rV(r)u$ and the right-hand side is integrable, $ru'(r)$ has a
finite limit at infinity. A nonzero limit would force logarithmic growth
of $u$, contrary to $u(r)\to0$. Therefore
\[
 ru'(r)=-\int_r^\infty\tau V(\tau)u(\tau)\,d\tau,
 \qquad |u'(r)|\le C_1(r+r^{-1})e^{-r^2/4}.
\]
In this case, the generalized Pohozaev function appearing in (IX) is
\begin{align*}
 J_{\mathrm F}(r;u)
 =\frac12r^{4/3}u'^2+\frac13r^{1/3}u'u+\frac19r^{-2/3}u^2
 -\frac12r^{4/3}(\omega+r^2)u^2+\frac14r^{4/3}u^4.
\end{align*}
The preceding Gaussian estimates show that every term tends to zero.
Thus $J_{\mathrm F}(r;u)\to0$ as $r\to\infty$. This verifies (IX) for every such exterior solution.
\par The positive solution exists and is unique by
Proposition~\ref{prop:fixed-frequency}. All hypotheses of
\cite[Theorem~4.1]{fukaya} have now been verified. Its functional on the
radial space equals
\[
 I(u)=\frac1{2\pi}\left(\frac12A_\omega(u)
                          -\frac14\int_{\mathbb R^2}u^4\,dx\right).
\]
Consequently, $I''(Q_\omega)$ is $1/(2\pi)$ times the bilinear form of
$H_\omega$. The nondegeneracy supplied by that theorem is exactly the
asserted kernel identity.
\end{proof}

\section{Uniqueness and nondegeneracy for the quartic trap}
\label{app:quartic-fukaya}

\begin{proposition}
\label{prop:quartic-radial-nondegeneracy}
Fix $\varepsilon>0$ and $\omega>-\lambda_0(\varepsilon)$.
There is at most one positive radial $H_\varepsilon$ solution of
\eqref{eq:quartic-stationary}. At that solution,
\[
 \ker\bigl(H_{\omega,\varepsilon}:
 H_{\varepsilon,\mathrm{rad},\mathbb R}
 \longrightarrow H_{\varepsilon,\mathrm{rad},\mathbb R}^{*}\bigr)=\{0\}.
\]
\end{proposition}

\begin{proof}
We check the criteria of Theorems 3.2 and 4.1 in Fukaya~\cite{fukaya},
retaining their condition numbers. Choose
\[
 p=3,\quad \rho_{\mathrm F}=\frac1{2\pi},\quad
 f_{\mathrm F}(r)=r,\quad
 g_{\mathrm F}(r)=\omega+r^2+\varepsilon r^4,\quad h_{\mathrm F}(r)=1.
\]
Then $f_{\mathrm F}=|\mathbb S^1|r\rho_{\mathrm F}$, as required by the
normalization in Section 4 of Fukaya~\cite{fukaya}. Its radial equation is
exactly the radial form of \eqref{eq:quartic-stationary}.
The auxiliary functions in that criterion are
\begin{align*}
a_{\mathrm F}
 =f_{\mathrm F}^{2(p+1)/(p+3)}h_{\mathrm F}^{-2/(p+3)}=r^{4/3},\;\;\;\;\;
 b_{\mathrm F}
 =-\tfrac12a_{\mathrm F}'+\frac{f_{\mathrm F}'}{f_{\mathrm F}}a_{\mathrm F}
   =\tfrac13r^{1/3},
\end{align*}
\begin{align*}
c_{\mathrm F}
 =-b_{\mathrm F}'+\frac{f_{\mathrm F}'}{f_{\mathrm F}}b_{\mathrm F}
   =\tfrac29r^{-2/3},\;\;\;
 D_{\mathrm F}
 =b_{\mathrm F}^2-a_{\mathrm F}(c_{\mathrm F}-a_{\mathrm F}g_{\mathrm F})
 =r^{2/3}\left(-\tfrac19+\omega r^2+r^4+\varepsilon r^6\right)
\end{align*}
\begin{align*}
 G_{\mathrm F}
 &=b_{\mathrm F}g_{\mathrm F}+\tfrac12c_{\mathrm F}'
                 -\tfrac12(a_{\mathrm F}g_{\mathrm F})'\\
 &=-\tfrac13r^{1/3}g_{\mathrm F}
       -\tfrac12r^{4/3}g_{\mathrm F}'-\tfrac2{27}r^{-5/3}\\
 &=-\frac{r^{-5/3}}{27}
      (2+9\omega r^2+36r^4+63\varepsilon r^6).
\end{align*}
Moreover,
\[
 U_{\mathrm F}(r)
 =\frac1r\int_0^r\tau(|\omega+\tau^2+\varepsilon\tau^4|+1)\,d\tau
 \le\frac{|\omega|+1}{2}r+\frac14r^3+\frac\varepsilon6r^5,
 \qquad V_{\mathrm F}(r)=\frac r2.
\]

\paragraph{Conditions (I)--(V).}
For (I), $f_{\mathrm F}$ and $h_{\mathrm F}$ are smooth and positive
on $(0,\infty)$. When $\omega<0$, the smooth coefficient $g_{\mathrm F}$ changes sign
. Fix $R>0$. Near zero,
\[
 f_{\mathrm F}(|g_{\mathrm F}|+h_{\mathrm F})=O(r),\qquad
 f_{\mathrm F}(|g_{\mathrm F}|+h_{\mathrm F})
      \int_r^R f_{\mathrm F}(\sigma)^{-1}\,d\sigma
       =O(r\log(R/r)),
\]
and both are integrable on $(0,R)$. Also, $\int_0^R dr/r=\infty$.
This verifies all three parts of (II). \\
For (III),
\[
 a_{\mathrm F}U_{\mathrm F}V_{\mathrm F}=O(r^{10/3})\to0,
 \qquad b_{\mathrm F}V_{\mathrm F}=\tfrac16r^{4/3}\to0.
\]
For (IV), we have
\[
 b_{\mathrm F}U_{\mathrm F}=O(r^{4/3})\to0,
 \quad
 c_{\mathrm F}-a_{\mathrm F}g_{\mathrm F}
 =\tfrac29r^{-2/3}-r^{4/3}(\omega+r^2+\varepsilon r^4)\to+\infty.
\]
Since it permits the extended value $+\infty$, (IVa) holds.\\
For (V), $G_{\mathrm F}<0$ near zero. If $G_{\mathrm F}(r)=0$, then
\[
 \omega r^2=-\frac29-4r^4-7\varepsilon r^6,
 \qquad
 D_{\mathrm F}(r)=r^{2/3}
       \left(-\frac13-3r^4-6\varepsilon r^6\right)<0.
\]
Thus alternative (Vb) holds for every allowed $\omega$.

\paragraph{The endpoint condition for uniqueness and condition (IX).}
We verify the stronger exterior-solution statement required in (IX).
Let $u\in H_{\varepsilon,\mathrm{rad},\mathbb R}
\cap C^2(\mathbb R^2\setminus\{0\})\cap C(\mathbb R^2)$ be positive
and solve the stationary equation outside some ball. The radial $H^1$
estimate yields $u(r)\to0$. For a sufficiently large $R$, let
\[
 a_u(r)=r^2+\varepsilon r^4+\omega-u(r)^2\ge r^2/2
       \qquad(r\ge R).
\]
The function $b(r)=e^{-r^2/4}$ satisfies
\[
 (-\partial_r^2-r^{-1}\partial_r+a_u)b
 =\bigl(1-r^2/4+a_u(r)\bigr)b>0.
\]
Choose $C$ so that $Cb(R)\ge u(R)$. Both functions tend to zero at
infinity. A positive maximum of $u-Cb$ would therefore be attained
inside the exterior interval and contradict the last differential
inequality and $a_u>0$. Hence
\[
 0<u(r)\le Ce^{-r^2/4}\qquad(r\ge R).
\]
Since $(ru')'=r a_u u$ and the right side is integrable at infinity,
$ru'(r)$ has a finite limit there. A nonzero limit would force logarithmic
growth of $u$, which is impossible. Therefore
\[
 ru'(r)=-\int_r^\infty\tau a_u(\tau)u(\tau)\,d\tau,
 \qquad
 |u'(r)|\le C_1(r^3+r+r^{-1})e^{-r^2/4}.
\]
By the radial equation $u''=a_u u-r^{-1}u'$, we obtain
\[
 |u''(r)|\le C_2(1+r^4)e^{-r^2/4}\qquad(r\ge R).
\]
For a global positive solution $Q$, smoothness at the origin together
with these estimates implies
\[
 Q+x\cdot\nabla Q\in H_\varepsilon,
 \qquad V_\varepsilon Q\in L^2(\mathbb R^2).
\]
Indeed, $Q+rQ'=O((1+r^4)e^{-r^2/4})$ and
$(Q+rQ')'=2Q'+rQ''=O((1+r^5)e^{-r^2/4})$ at infinity, so both the
gradient norm and the quartic weighted norm are finite.
The generalized Pohozaev function is
\begin{align*}
 J_{\mathrm F}(r;u)
 =\tfrac12r^{4/3}u'^2+\tfrac13r^{1/3}u'u+\tfrac19r^{-2/3}u^2
 -\tfrac12r^{4/3}(\omega+r^2+\varepsilon r^4)u^2
       +\tfrac14r^{4/3}u^4.
\end{align*}
By the bounds just proved, every term tends to zero. Thus (IX) holds
for every positive exterior solution in the stipulated class, not just
for a previously chosen ground state.
\par By the local elliptic regularity and the
strong maximum principle, we obtain the positive radial global $H_\varepsilon$ solution is smooth and has a
positive value at the origin. It therefore belongs to the solution class
of problem (1.5) in Fukaya~\cite{fukaya}. The just-established limit
$J_{\mathrm F}(r;u)\to0$ supplies the additional endpoint condition in
its Theorem 3.2, so this theorem yields at most one such solution.
No vanishing condition on $J_{\mathrm F}$ is imposed at zero. In fact,
smoothness and radiality yield
\[
 J_{\mathrm F}(r;u)\sim\tfrac19u(0)^2r^{-2/3}\to+\infty
       \qquad(r\downarrow0),
\]
consistently with (IVa). Equations (3.1)--(3.2) in Fukaya~\cite{fukaya} are
the identity $J'=Gu^2$ and the definition of $J$, rather than extra
endpoint assumptions.

\medskip\noindent\textbf{Conditions (VI)--(VIII) and the radial kernel.}\par
Since $V_\varepsilon$ is locally bounded
and $\int_{|x|>R}V_\varepsilon u^2\,dx\to0$ for each $u$ in that space, the cutoff and mollification argument in
Appendix~\ref{app:radial-nondegeneracy} also yields density in
$H_{\varepsilon,\mathbb R}$. From rotations act isometrically, it follows that
averaging approximants over rotations preserves convergence to a radial
limit.
By the coercivity estimate in Lemma~\ref{lem:quartic-form-compactness},
the completion \(X_\rho\) in the cited theorem is
\(H_{\varepsilon,\mathbb R}\) with an equivalent norm. Its subspace \(X\)
is the real radial subspace. The corresponding space \(L\) is radial
\(L^4\), up to a constant normalization factor. The first comparison in
(VI) follows from the continuous \(L^4\) embedding. For the second, observe that
\[
 \int\bigl(|\nabla u|^2+|V_\varepsilon+\omega|u^2\bigr)\,dx
 \le A_\varepsilon(u)+|\omega|M(u)
 \le (1+|\omega|)\|u\|_{H_\varepsilon}^2,
\]
whereas $A_{\omega,\varepsilon}(u)$ controls this norm from below.
Both required infima of norm ratios are consequently positive.
By the compactness of the embedding into $L^4$, we can prove (VIIa).
For (VIII), every real weak solution in $H_{\varepsilon,\mathbb R}$ near the origin
satisfies
\[
 -\Delta u=u^3-(V_\varepsilon+\omega)u.
\]
The local two-dimensional Sobolev embeddings place the right-hand side in
$L^p_{\mathrm{loc}}$ for every finite $p$. Elliptic regularity with $p>2$
gives continuity at the origin, and bootstrapping yields smoothness.
\par All conditions (I)--(IX) have now been checked.
Lemma~\ref{lem:quartic-nehari} supplies a positive solution, and
Lemma~\ref{lem:quartic-radial-symmetry} yields its radial symmetry.
Together with the uniqueness just proved, we can apply Theorem 4.1 of
\cite{fukaya} without assuming differentiability
of the solution branch. The radial functional in that theorem is
\[
 I(u)=\frac1{2\pi}
       \left(\frac12A_{\omega,\varepsilon}(u)-\frac14C(u)\right),
\]
so its second derivative is $1/(2\pi)$ times the bilinear form of
$H_{\omega,\varepsilon}$. Its asserted radial kernel identity is
exactly the one stated above.
\end{proof}

\begin{proposition}[Full real nondegeneracy]
\label{prop:quartic-full-nondegeneracy}
For every $\omega>-\lambda_0(\varepsilon)$,
\[
 \ker\bigl(H_{\omega,\varepsilon}:H_{\varepsilon,\mathbb R}
                  \longrightarrow H_{\varepsilon,\mathbb R}^*\bigr)=\{0\}.
\]
The Hessian of the complex action retains the phase direction
$iQ_{\omega,\varepsilon}$ in its kernel.
\end{proposition}

\begin{proof}
For this proof, we abbreviate $Q=Q_{\omega,\varepsilon}$ and $p_0=-Q'>0$
on $(0,\infty)$ by Lemma~\ref{lem:quartic-radial-symmetry}. By differentiating the radial equation, we have
\[
 \left(-\partial_r^2-r^{-1}\partial_r+r^{-2}
           +V_\varepsilon+\omega-3Q^2\right)p_0
       =V_\varepsilon'Q>0.
\]
For an angular Fourier mode of order $\ell\ge1$, its radial form domain is
\[
 \mathcal D_\ell=\left\{h\in H^1_{\mathrm{loc}}(0,\infty):
 \int_0^\infty\left(|h'|^2+
       (1+V_\varepsilon+\ell^2/r^2)|h|^2\right)r\,dr<\infty\right\}.
\]
On this space, we define
\[
 q_\ell[h]=\int_0^\infty\left(|h'|^2+
    (V_\varepsilon+\omega-3Q^2+\ell^2/r^2)|h|^2\right)r\,dr.
\]
For \(h\in C_c^\infty(0,\infty)\), integration by parts on its compact
support gives the ground-state transform
\[
 q_1[h]=\int_0^\infty p_0^2\left|\left(\frac h{p_0}\right)'\right|^2r\,dr
       +\int_0^\infty\frac{V_\varepsilon'Q}{p_0}|h|^2r\,dr.
\]
Both terms on the right are nonnegative. We extend the resulting lower
bound by density, without presupposing global integrability of \(h/p_0\).
\par Near zero, choose a cutoff that vanishes on \((0,\delta)\), equals one
on \((2\delta,\infty)\), and has derivative bounded by \(C/\delta\). For
\(h\in\mathcal D_\ell\) with \(\ell\ge1\), the additional gradient error is
bounded by
\[
 C\delta^{-2}\int_\delta^{2\delta}|h(r)|^2r\,dr
 \le C\int_\delta^{2\delta}\frac{|h(r)|^2}{r}\,dr\longrightarrow0,
\]
because the centrifugal energy is finite. At infinity, use a cutoff on
\((R,2R)\) with derivative \(O(R^{-1})\); its gradient error is at most
\(C R^{-2}\int_R^{2R}|h|^2r\,dr\to0\). The remaining errors are tails of
the defining form norm. Smooth approximation on compact annuli therefore
proves that \(C_c^\infty(0,\infty)\) is dense in \(\mathcal D_\ell\).
\par Choose \(h_j\in C_c^\infty(0,\infty)\) with \(h_j\to h\) in
\(\mathcal D_1\). After passing to a subsequence, \(h_j\to h\) and
\(h_j'\to h'\) almost everywhere on compact subsets of \((0,\infty)\).
Consequently,
\[
 \left(\frac{h_j}{p_0}\right)'\longrightarrow
 \left(\frac h{p_0}\right)'\qquad\text{almost everywhere}.
\]
Since \(Q\) is bounded by smoothness and the decay proved above, the
negative part of its multiplication term is controlled by the defining
form norm; hence \(q_1[h_j]\to q_1[h]\). Fatou's lemma, applied separately
to the two nonnegative terms in the transform, now yields
\[
 q_1[h]\ge
 \int_0^\infty p_0^2\left|\left(\frac h{p_0}\right)'\right|^2r\,dr
 +\int_0^\infty\frac{V_\varepsilon'Q}{p_0}|h|^2r\,dr.
\]
The last integral is strictly positive for every nonzero
\(h\in\mathcal D_1\), because \(V_\varepsilon'Q/p_0>0\) on \((0,\infty)\).
Thus \(q_1[h]>0\), and for \(\ell\ge1\),
\[
 q_\ell[h]=q_1[h]+(\ell^2-1)
                    \int_0^\infty\frac{|h|^2}{r}\,dr>0
       \qquad(0\ne h\in\mathcal D_\ell).
\]
\par Finally, let a real weak kernel vector in \(H_\varepsilon\) be given and
expand it in the real orthogonal Fourier basis on \(\mathbb S^1\).
Parseval's identity for the gradient and weighted \(L^2\) norms shows that
each coefficient of order \(\ell\ge1\) belongs to \(\mathcal D_\ell\).
Since the coefficients of the operator are radial, each coefficient solves
the weak equation in its own mode. Testing by that coefficient is justified
by its form-domain membership and the density proved above. The resulting
identity \(q_\ell[h]=0\) forces \(h=0\). The zeroth mode vanishes by
Proposition~\ref{prop:quartic-radial-nondegeneracy}. Completeness of the
Fourier basis therefore shows that the original kernel vector is zero.
\par
For the phase direction, we regard the complex space $H_\varepsilon$ as a real Hilbert
space. By phase invariance and $S_{\omega,\varepsilon}'(Q)=0$,
\[
 S_{\omega,\varepsilon}'(e^{i\theta}Q)[h]
 =S_{\omega,\varepsilon}'(Q)[e^{-i\theta}h]=0
 \qquad(h\in H_\varepsilon,\ \theta\in\mathbb R).
\]
Differentiating at $\theta=0$ yields
$S_{\omega,\varepsilon}''(Q)[iQ,h]=0$ for every $h\in H_\varepsilon$.
\end{proof}


\begin{thebibliography}{99}\raggedright

\bibitem{berestyckicazenave} H. Berestycki and T. Cazenave, Instabilit\'e
des \'etats stationnaires dans les \'equations de Schr\"odinger et de
Klein--Gordon non lin\'eaires, C. R. Acad. Sci. Paris S\'er. I Math. 293
(1981), 489--492.
\bibitem{caoyanyu} D. Cao, S. Yan and W. Yu, Topological degree for
normalized solutions of the nonlinear Schr\"odinger equations, J. Funct. Anal. 290 (2026), no.~12, 111446. doi:10.1016/j.jfa.2026.111446.
\bibitem{carles} R. Carles, Critical nonlinear Schr\"odinger equations with
and without harmonic potential, Math. Models Methods Appl. Sci. 12 (2002),
no.~10, 1513--1523. doi:10.1142/S0218202502002215.
\bibitem{cazenavelions} T. Cazenave and P.-L. Lions, Orbital stability of
standing waves for some nonlinear Schr\"odinger equations, Comm. Math. Phys.
85 (1982), no.~4, 549--561. doi:10.1007/BF01403504.
\bibitem{dalfovo} F. Dalfovo, S. Giorgini, L. P. Pitaevskii and S. Stringari,
Theory of Bose--Einstein condensation in trapped gases, Rev. Mod. Phys. 71
(1999), no.~3, 463--512.
doi:10.1103/RevModPhys.71.463.
\bibitem{dovetta} S. Dovetta, E. Serra and P. Tilli, Action versus energy
ground states in nonlinear Schr\"odinger equations, Math. Ann. 385 (2023),
1545--1576. doi:10.1007/s00208-022-02382-z.
\bibitem{fukaya} N. Fukaya, Uniqueness and nondegeneracy of ground states for
nonlinear Schr\"odinger equations with attractive inverse-power potential,
Commun. Pure Appl. Anal. 20 (2021), no.~1, 121--143. doi:10.3934/cpaa.2020260.
Author version: arXiv:1903.10227v2.
\bibitem{fik} N. Fukaya, M. Ikeda and H. Kikuchi,
Stability of standing waves for all frequencies to nonlinear
Schr\"odinger equations with potentials in one dimension,
Partial Differ. Equ. Appl. 7 (2026), article~16.
doi:10.1007/s42985-026-00379-w. Author version: arXiv:2509.23016v1.
\bibitem{fukuizumi} R. Fukuizumi, Stability of standing waves for nonlinear
Schr\"odinger equations with critical power nonlinearity and potentials,
Adv. Differential Equations 10 (2005), no.~3, 259--276.
doi:10.57262/ade/1355867879.
\bibitem{fukuizumiohta} R. Fukuizumi and M. Ohta, Stability of standing
waves for nonlinear Schr\"odinger equations with potentials, Differential
Integral Equations 16 (2003), no.~1, 111--128. doi:10.57262/die/1356060699.
\bibitem{gss1} M. Grillakis, J. Shatah and W. A. Strauss, Stability theory
of solitary waves in the presence of symmetry. I, J. Funct. Anal. 74 (1987),
no.~1, 160--197.
doi:10.1016/0022-1236(87)90044-9.
\bibitem{gss2} M. Grillakis, J. Shatah and W. A. Strauss, Stability theory
of solitary waves in the presence of symmetry. II, J. Funct. Anal. 94
(1990), no.~2, 308--348.
doi:10.1016/0022-1236(90)90016-E.
\bibitem{guoliluo} Y. Guo, Y. Li and Y. Luo, Ground states of attractive
Bose gases in rotating anharmonic traps, J. Funct. Anal. 286
(2024), no.~3, 110243. doi:10.1016/j.jfa.2023.110243.
\bibitem{guolinwei} Y. Guo, C. Lin and J. Wei, Local uniqueness and refined
spike profiles of ground states for two-dimensional attractive
Bose--Einstein condensates, SIAM J. Math. Anal. 49 (2017), no.~5,
3671--3715. doi:10.1137/16M1100290.
\bibitem{guowzz} Y. Guo, Z.-Q. Wang, X. Zeng and H.-S. Zhou, Properties of
ground states of attractive Gross--Pitaevskii equations with multi-well
potentials, Nonlinearity 31 (2018), no.~3, 957--979.
doi:10.1088/1361-6544/aa99a8.
\bibitem{hajaiejsong} H. Hajaiej and L. Song, Uniqueness of normalized
ground states for NLS models, Math. Z. 310 (2025), article~8.
doi:10.1007/s00209-025-03705-x. Author version: arXiv:2302.09681v2.
\bibitem{hiroseohta} M. Hirose and M. Ohta, Uniqueness of positive solutions
to scalar field equations with harmonic potential, Funkcial. Ekvac. 50
(2007), no.~1, 67--100. doi:10.1619/fesi.50.67.
\bibitem{kwong} M. K. Kwong, Uniqueness of positive solutions of
$\Delta u-u+u^p=0$ in $\R^n$, Arch. Rational Mech. Anal. 105 (1989), no.~3,
243--266. doi:10.1007/BF00251502.
\bibitem{ktv09} R. Killip, T. Tao and M. Visan, The cubic nonlinear
Schr\"odinger equation in two dimensions with radial data, J. Eur. Math.
Soc. 11 (2009), no.~6, 1203--1258.
https://doi.org/10.4171/JEMS/180 .
\bibitem{lecoz} S. Le Coz, Standing waves in nonlinear Schr\"odinger
equations, in Analytical and Numerical Aspects of Partial Differential
Equations, de Gruyter, Berlin, 2009, 151--192.
doi:10.1515/9783110212105.151.
\bibitem{ntv} B. Noris, H. Tavares and G. Verzini, Existence and orbital
stability of the ground states with prescribed mass for the $L^2$-critical
and supercritical NLS on bounded domains, Anal. PDE 7 (2014), no.~8,
1807--1838. doi:10.2140/apde.2014.7.1807.
\bibitem{songzou} L. Song and W. Zou, Uniqueness of positive solutions of
double-power nonlinear stationary Schr\"odinger equations: the fixed
frequency case and the fixed mass case, preprint, 2026.
arXiv:2609.15882v1. https://doi.org/10.48550/arXiv.2609.15882 .
\bibitem{stanislavova} M. Stanislavova and A. G. Stefanov, Ground states for
the nonlinear Schr\"odinger equation under a general trapping potential,
J. Evol. Equ. 21 (2021), 671--697. doi:10.1007/s00028-020-00596-9.
\bibitem{taobook} T. Tao, Nonlinear Dispersive Equations: Local and Global
Analysis, CBMS Regional Conference Series in Mathematics 106, American
Mathematical Society, Providence, RI, 2006.
doi:10.1090/cbms/106.
\bibitem{weinstein83} M. I. Weinstein, Nonlinear Schr\"odinger equations and
sharp interpolation estimates, Comm. Math. Phys. 87 (1983), no.~4, 567--576.
doi:10.1007/BF01208265.
\bibitem{weinstein85} M. I. Weinstein, Modulational stability of ground
states of nonlinear Schr\"odinger equations, SIAM J. Math. Anal. 16 (1985),
no.~3, 472--491.
doi:10.1137/0516034.
\bibitem{weinstein86} M. I. Weinstein, Lyapunov stability of ground states
of nonlinear dispersive evolution equations, Comm. Pure Appl. Math. 39
(1986), no.~1, 51--67.
doi:10.1002/cpa.3160390103.
\bibitem{zhang00} J. Zhang, Stability of attractive Bose--Einstein
condensates, J. Stat. Phys. 101 (2000), no.~3--4, 731--746.
doi:10.1023/A:1026437923987.

\end{thebibliography}
\end{document}